\documentclass[11pt]{article}
\usepackage[T1]{fontenc}
\usepackage{lmodern,amsmath,amssymb,amsthm,mathtools,mathrsfs}
\usepackage{microtype,enumitem,booktabs,longtable,tabularx,array,float,needspace}
\usepackage[a4paper,margin=27mm]{geometry}
\usepackage[hidelinks,hypertexnames=false,bookmarksdepth=2]{hyperref}
\numberwithin{equation}{section}
\newtheorem{main}{Theorem}

\newtheorem{theorem}{Theorem}[section]
\newtheorem{lemma}[theorem]{Lemma}
\newtheorem{proposition}[theorem]{Proposition}
\newtheorem{corollary}[theorem]{Corollary}
\theoremstyle{definition}

\newtheorem{remark}[theorem]{Remark}

\newcommand{\T}{\mathbb T}
\newcommand{\R}{\mathbb R}
\newcommand{\C}{\mathbb C}
\newcommand{\Z}{\mathbb Z}
\newcommand{\N}{\mathbb N}
\newcommand{\Leb}{\operatorname{Leb}}
\newcommand{\DC}{\operatorname{DC}}
\newcommand{\Span}{\operatorname{span}}
\newcommand{\Ran}{\operatorname{Ran}}
\newcommand{\arx}[1]{\href{https://arxiv.org/abs/#1}{arXiv:#1}}
\newcommand{\ppg}[2]{#1\textendash #2}
\newcommand{\runinhead}[1]{\par\addvspace{\baselineskip}\noindent\textbf{#1}}
\hypersetup{
  pdftitle={Zero KAM measure near a Diophantine torus},
  pdfauthor={Wen Si}
}
\title{Zero KAM measure near a Diophantine torus}
\author{{\sc Wen Si}\thanks{E-mail: \texttt{siwenmath@sdu.edu.cn}}\\
  {\small School of Mathematics, Shandong University}\\
  {\small Jinan, Shandong 250100, People's Republic of China}
}
\date{}

\begin{document}
\raggedbottom
\maketitle
\begin{abstract}
We construct a real analytic Hamiltonian in twelve degrees of freedom
with a Diophantine Lagrangian torus near which the union of all local
KAM tori has Lebesgue measure zero. Within a fixed tube every $C^1$ embedded
full dimensional torus whose flow is $C^1$ conjugate to a rationally independent
translation lies in one action hyperplane. This disproves the torus
part of Herman's conjecture for Hamiltonian flows as formulated by
Fayad and Krikorian. The example has a cubic Birkhoff normal form
whose frequency jet spans a space of dimension four. With
this normal form fixed, every nonempty closed interval in $[0,1]$
occurs as the set of limit points of the relative KAM measure, even
for a forward Lyapunov unstable central torus. The construction
uses nonreal poles to prescribe exact resonances on real intervals,
beyond any given finite frequency cutoff. For a class with affine
divisors we also prove density one and characterize Lyapunov
stability by cancellation at real resonances.
\end{abstract}

\runinhead{2020 Mathematics Subject Classification.}
Primary 37J40. Secondary 37J25, 70H08.

\vskip 2mm
\setcounter{tocdepth}{1}
\tableofcontents
\setcounter{tocdepth}{2}

\section{Introduction}

Let $\mathcal T_0$ be a Lagrangian torus on which a real analytic
Hamiltonian flow is analytically conjugate to translation by a
Diophantine frequency $\omega$. In local action and angle coordinates
we write
\[
 \mathcal T_0=\T^d\times\{0\},\qquad
 \mathcal B_r=\T^d\times\{I\in\R^d:|I|<r\},\qquad
 \T^d=\R^d/\Z^d .
\]
Denote by $m_H(r)$ the fraction of $\mathcal B_r$ covered by
whole invariant Lagrangian tori carrying analytically conjugate
Diophantine translations. We call these KAM tori. Eliasson, Fayad
and Krikorian \cite[Theorem A]{EFK} proved that $\mathcal T_0$
is never isolated among them. We construct an analytic Hamiltonian
with twelve degrees of freedom for which
\[
             m_H(r)=0\qquad (0<r\le\epsilon)
\]
for some fixed $\epsilon>0$. In fact every invariant $C^1$ torus
of dimension twelve in $\mathcal B_\epsilon$ whose flow is $C^1$
conjugate to a rationally independent translation lies in $I_{11}=0$.
Almost every point of this hypersurface, with respect to its induced
volume, belongs to a KAM torus.

\subsection{The conjecture for a given torus}
Herman \cite[Conjecture 3.4]{Herman} considers an analytic
symplectic diffeomorphism fixing the origin in $\R^{2d}$. Its
derivative is symplectically conjugate to plane rotations
of angles $2\pi\alpha_j$ satisfying, with $|k|_1=\sum_j|k_j|$,
\[
 \min_{p\in\Z}|k\cdot\alpha-p|\ge c |k|_1^{-b}
 \qquad (0\ne k\in\Z^d)
\]
for some $c,b>0$. The conjecture asks for invariant Lagrangian
tori of positive total measure in every neighbourhood of the
fixed point, without a twist assumption.

Fayad and Krikorian \cite[Conjecture 4.2]{FK} formulate
the positive measure question for analytic Hamiltonian flows.
The reference object is either an elliptic equilibrium with
Diophantine linear frequencies or an existing KAM torus.
They then ask what can be said about density. Density one is
part of their definition of KAM stability \cite[\S4.2]{FK}.
We use the local formulation of Bounemoura and Farr\'e
\cite[\S1, following (1.5)]{BF}, which counts whole tori
contained in the action tube of radius $r$.

Theorem~\ref{thm:exclusion} disproves the assertion for a
given torus. Its conclusion of zero measure in a fixed tube
answers both the positive measure and density one questions
in that setting. The elliptic equilibrium and fixed point
formulations involve different local geometry. In action and
angle coordinates an elliptic equilibrium is obtained by
collapsing the angular directions through the map
\[
 (I_j,\theta_j)\longmapsto
   \sqrt{I_j/\pi}\,(\cos 2\pi\theta_j,\sin 2\pi\theta_j).
\]
The map is singular at $I_j=0$. An analytic function near the
zero section of $T^*\T^d$ need not descend to an analytic
function at the resulting point. At an elliptic equilibrium
Eliasson, Fayad and Krikorian \cite{EFKell} obtain real tori of
positive measure under a transversality condition, whereas their
degenerate alternative provides a family of complex invariant tori.
The argument below concerns real tori near the zero section.

\subsection{Non-isolation and positive measure}
The persistence theorems of Kolmogorov \cite{Kol} and
Arnol'd \cite{Arn}, and Moser's invariant curve theorem for
annulus maps \cite{Mos}, use variation of the frequency to
control the measure lost at resonances. Near a given torus one
can see this variation by writing
\[
 H(\theta,I)=\omega\cdot I+\tfrac12 I^T A(\theta)I+O(|I|^3),
 \qquad \overline A=\int_{\T^d}A(\theta)\,d\theta .
\]
The twist condition is $\det\overline A\ne0$. Bounemoura \cite[Theorem 1]{Bou}
proves KAM stability under this condition even for a
nonresonant Liouville frequency. For a Diophantine torus the higher derivatives of the
formal Birkhoff normal form $N_H$ also enter the measure estimate.
Write $\ell(H)$ for the dimension of the real span of the
derivatives of $\nabla N_H$ at zero, including its value there.
For a multi-index $\alpha$ we use $|\alpha|=\sum_i\alpha_i$
and $\partial_I^\alpha=\prod_i\partial_{I_i}^{\alpha_i}$.

Full span, $\ell(H)=d$, is the formal counterpart of
R\"ussmann's frequency condition \cite{R01}. In this case
Eliasson, Fayad and Krikorian \cite[Theorem C]{EFK} obtain
density one. Bounemoura and Farr\'e \cite[Theorem C]{BF}
bound the relative measure of the complement by
$\exp(-c r^{-1/(\tau+1)})$, where $\tau$ is a Diophantine
exponent of $\omega$. When $\ell(H)<d$ their Theorem B gives an
analytic coisotropic subvariety of dimension $2d-\ell(H)$
through the given torus, foliated by tori with its same
frequency. When $\ell(H)=1$, R\"ussmann's theorem in the
torus setting \cite[\S6]{EFK}, related to his theorem at an
equilibrium \cite{R67}, gives a foliation of the whole
neighbourhood by tori with frequencies in the line
$\R\omega$. Thus the question of measure beyond the
same-frequency family arises when $2\le\ell(H)<d$.
For $d=2$ the two extreme cases exhaust the possibilities.

Garay and van Straten \cite[p.~1]{GvSiso} give a direct proof
of the existence of isochronous families. Their convention for
the frequency space is important here. If
\[
 V_+=\Span_{\R}\{\partial_I^\alpha\nabla N_H(0):|\alpha|\ge1\},
 \qquad V_H=\R\omega+V_+,
\]
then $\ell(H)=\dim V_H$, whereas their degeneracy condition is
$V_+\ne\R^d$. For each nonzero $n\in V_+^\perp$ they obtain
a real analytic family of invariant Lagrangian tori of frequency
$\omega$ close to $I=tn$ for $|t|$ small.

In our example $s=I_{11}$ and
\[
 N_H(I)=H_0(I)=\omega\cdot I+s\,v\cdot I+s^2 I_9 ,
\]
where the algebraic vectors $\omega,v$ are specified in
\eqref{eq:special-bnf}. With $e_j$ denoting the $j$th coordinate vector,
\[
 V_+=\Span\{v,e_9,e_{11}\},\qquad
 \dim V_+=3,\qquad \ell(H)=4 .
\]
Our example admits the following nested sets, restricted to the
fixed tube,
\[
 \underbrace{\mathcal B_\epsilon\cap\{s=v\cdot I=0\}}_{\dim 22}
 \ \subset\
 \underbrace{\mathcal B_\epsilon\cap\{s=0\}}_{\dim 23}
 \ \subset\
 \underbrace{\mathcal B_\epsilon}_{\dim 24}.
\]
The first is foliated by tori of frequency $\omega$. Allowing
the frequency to vary fills the second up to relative measure
zero. The upper bound in Theorem~\ref{thm:exclusion} comes
from excluding every torus of the stated kind that meets its
complement. Section~\ref{sec:mass} also gives a variant with
zero ambient measure when Diophantine tori of smaller dimension
are included.

For smooth Hamiltonians, Eliasson, Fayad and Krikorian
\cite[Theorem E]{EFK} construct drift off an action
hyperplane near a Diophantine torus for $d\ge4$. The
construction works in every Gevrey class of order greater
than one. Fayad and Saprykina \cite[Remark 1]{FS} discuss
the smooth torus example for $d=3$. In the analytic category
Farr\'e and Fayad \cite[Theorem G]{FF} obtain unbounded
trajectories outside $I_d=0$ with a linear Birkhoff normal
form. They require a nonresonant
$\omega=(\widetilde\omega,\omega_d)$ for which
$\log |k_i\cdot\widetilde\omega|/|k_i|\to-\infty$
along an unbounded sequence of integer vectors. The frequency of our central torus satisfies
$|k\cdot\omega|\ge\gamma |k|_1^{-11}$ for some $\gamma>0$
and every nonzero $k\in\Z^{12}$, as we prove in \eqref{eq:alg}. The exclusion concerns a fixed tube and
allows compact resonant tori outside the central slice, as
Corollary~\ref{cor:cutoff} shows.

\subsection{Effective stability and Lyapunov instability}
Effective stability concerns the time for which nearby orbits
remain close to the reference torus. Bounemoura, Fayad and
Niederman \cite{BFN} prove a doubly exponential stability time
for generic Hamiltonians with a prescribed Diophantine torus.
If one allows an exceptional set of initial conditions, the
genericity assumption can be dropped. For each sufficiently
small $r$, Bounemoura and Farr\'e \cite[Theorem A]{BF} construct an
open set $U_r$ in the action tube $\mathcal B_r$ such that
\[
 \frac{\Leb_{2d}(\mathcal B_r\setminus U_r)}
      {\Leb_{2d}(\mathcal B_r)}\le e^{-c r^{-a}},
 \qquad a=\frac{1}{\tau+1}.
\]
Here $\tau$ is a Diophantine exponent for the central
frequency. For each initial condition in $U_r$ there is a vector
$\omega_*\in\R^d$ such that, on a lift of the angles,
\[
 \begin{aligned}
 |\theta(t)-\theta(0)-t\omega_*|&\le Cr,\\
 |I(t)-I(0)|&\le Cr^2
 \end{aligned}
 \qquad \bigl(|t|\le\exp\exp(c r^{-a})\bigr).
\]
They ask \cite[p.~3291]{BF} whether $U_r$ contains a set
of positive measure filled by Diophantine quasi-periodic
tori. For the example in Theorem~\ref{thm:exclusion}, all
whole KAM tori in any such $U_r$ lie in the zero-measure
slice $I_{11}=0$. Moreover, Corollary~\ref{cor:cutoff}
shows that even a family of actual translation tori filling
asymptotically the whole tube can pass any prescribed finite
divisor test while every frequency in that family has an
exact integer relation beyond the cutoff.

\subsection{The information contained in the normal form}
Krikorian \cite[Question B]{Kri} asks what the convergence of
a Birkhoff normal form implies for dynamics. His results on
analytic twist maps give quantitative bounds on the area
left uncovered by invariant curves near an elliptic fixed
point or an invariant circle. Our results show that for a
torus in several degrees of freedom, one and the same cubic
normal form can arise with zero KAM measure or with density
one. Theorem~\ref{thm:spectrum} prescribes the local
measure via a measurable set of action levels. In particular,
every nonempty closed interval in $[0,1]$ occurs as the set of
accumulation values of the relative KAM measure. All these
examples can be chosen forward Lyapunov unstable. In particular,
at the same polynomial $H_0$ one can realize each of
\[
 m_H(r)\equiv0,\qquad m_H(r)\asymp r,\qquad
 m_H(r)\longrightarrow1,\qquad
 \liminf_{r\downarrow0}m_H(r)=0<1=\limsup_{r\downarrow0}m_H(r).
\]
Here $\asymp$ means comparison from above and below by fixed
positive multiples. The second possibility separates positive
measure in every tube from positive lower density. The last
shows that even the existence of a density is undetermined by
the full formal normal form.

Farr\'e and Fayad \cite[Theorem B]{FF} constructed
Lyapunov unstable tori with arbitrary prescribed frequencies
in $d\ge3$, answering the torus question in
\cite[Question 18]{FK}. Their convergent normal
forms also answer the question of Eliasson discussed in
\cite[Section~3, question (ii)]{FF}. In their two constructions,
with $s=I_d$, the normal forms are
\[
 \widehat N=\omega\cdot I+sI_1,\qquad
 \overline N=\omega\cdot I+\sum_{j=1}^{d-1}s^j I_j .
\]
For Diophantine $\omega$ the form $\overline N$ has full
frequency span, so density one follows from
\cite[Theorem C]{EFK}. In dimension $d\ge4$ the span for
$\widehat N$ is the proper subspace
$\Span\{\omega,e_1,e_d\}$. Farr\'e and Fayad
\cite[Remark 1]{FF} observed that the conjecture for a
given torus would imply positive measure accumulation
also for their unstable examples with $\widehat N$.
Theorem~\ref{thm:affine} gives density one for their
explicit Hamiltonians in this case. It applies to arbitrary
analytic potentials in the same affine class and characterizes
Lyapunov stability there by cancellation at the real resonant
hyperplanes.

\subsection{Resonance intervals and the measure of whole tori}
The counterterm construction of \cite[Corollaries 4.3 and 4.4]{EFK}
gives a smooth frequency map whose Taylor series is the formal
frequency $\nabla N_H$. In the full span case a finite collection of
derivatives controls all integer directions. When the span is proper,
a component transverse to it can vanish to every order at the
origin. Arithmetic estimates for nondegenerate maps
\cite{G16,KM} require control of the image as well as its derivatives.
Our construction makes the transverse component explicit and
computes its effect on the measure of invariant tori.

The exact resonances come from a smooth correction $F(s)$
to the last angular velocity, with $s=I_{11}$. All
derivatives of $F$ at zero vanish, whereas on prescribed
intervals tending to zero one has
\[
 F(s)=b,\qquad P+Q(\omega_{12}+b)=0 ,
 \qquad b\ne0,\quad P\in\Z,\quad Q\in\Z_{>0}.
\]
Section~\ref{sec:poles} realizes these constant values by
sums of polar parts of quadratic Fourier divisors. Their
poles are arranged along two sequences of circles. The
interpolation must use actual integer Fourier modes and
coefficients that decay exponentially in the mode size.
In their normal form at a nonresonant critical
point, Garay and van Straten \cite{GvSnormal} retain poles
along resonance hyperplanes in the frequency variables and
recover the Birkhoff normal form by formal expansion. Here the
locations of the nonreal poles in the action variable $s$ are
chosen so that the sum takes prescribed constant values on
real intervals accumulating at zero. The separation of regions
by accumulating poles also occurs in
\cite[\S\S1.6 and 1.7]{GvSmonogenic}. Proposition~\ref{prop:implicit}
uses the same interpolation to construct an implicit frequency
graph whose Taylor coefficients span a line although its values
span a plane in every neighbourhood of the origin.

The distinction between formal and actual frequencies has a
second consequence. A family of embeddings obtained by solving
a homological equation gives a lower bound on $m_H(r)$. An
upper bound must also account for tori with arbitrary winding.
We prove that the winding matrix of every candidate torus is
unimodular after the first change of variables. Averaging then
transfers the resonance to its translation vector. On transition
intervals, where the correction need not be constant, a separate
Fourier coefficient forces an action to exceed the width of
the tube. Together the two arguments give exclusion at every
nonzero level. By leaving selected levels free of the prescribed
resonances we obtain the measure profiles of
Theorem~\ref{thm:spectrum}.

Section~\ref{sec:main-results} gives the precise statements.
Sections~\ref{sec:poles} and~\ref{sec:realization} construct
the correction and realize it in an analytic Hamiltonian.
Section~\ref{sec:mass} proves the exclusion and volume assertions.
Section~\ref{sec:affine} treats affine divisors, for which analytic
division characterizes stability.

\section{Preliminaries and main results}\label{sec:main-results}

\subsection{Local KAM measure and Lyapunov stability}

We denote the integer matrices of determinant $\pm1$ in dimension
$d$ by $\mathrm{GL}(d,\Z)$. We use the Euclidean norm $|\cdot|$ for vectors, the associated
operator norm for matrices and $|x|_\infty=\max_j|x_j|$ for strip
widths. For a vector $x$ we write $x_{a:b}=(x_a,\ldots,x_b)$.
The symbol $\Leb_j$ denotes Lebesgue measure in dimension $j$,
with normalized Haar measure in each angular variable. Constants
$c,C>0$ in estimates may change from line to line and are independent
of the shrinking radius and the Fourier indices unless indicated.
For $g$ on $\T^d$ our Fourier convention is
\[
 \widehat g(k)=\int_{\T^d}g(\theta)e^{-2\pi i k\cdot\theta}\,d\theta,
 \qquad \langle g\rangle=\widehat g(0).
\]
We use the same convention on tori of other dimensions.

Let $H$ be real analytic in a neighbourhood of the zero section of
$T^*\T^d$, where $\T^d=\R^d/\Z^d$, and suppose that
\begin{equation}\label{eq:general}
 H(\theta,I)=\omega\cdot I+O(|I|^2),\qquad
 \omega\in\DC(\gamma,\tau),\qquad \tau>d-1 .
\end{equation}
Here $\gamma>0$ and
\[
 \DC(\gamma,\tau)=\{\nu\in\R^d:
 |k\cdot\nu|\ge\gamma |k|_1^{-\tau}\quad(0\ne k\in\Z^d)\},
 \qquad |k|_1=\sum_j|k_j|.
\]
The Hamiltonian vector field is $X_H=(H_I,-H_\theta)$, where
subscripts denote partial derivatives. A vector is Diophantine if it
belongs to some $\DC(\gamma,\tau)$ with $\gamma>0$ and $\tau>d-1$.
Rational independence means only that $k\cdot\omega\ne0$ for
$0\ne k\in\Z^d$.
The torus $\mathcal T_0=\T^d\times\{0\}$ carries the translation
of frequency $\omega$.

By a KAM torus we mean an analytic invariant Lagrangian $d$-torus
whose flow is analytically conjugate to a Diophantine translation.
Let $B_r^d$ be the open Euclidean ball, abbreviated to $B_r$ when
the dimension is clear, and put
$\mathcal B_r=\T^d\times B_r^d$. Define
\[
 m_H(r)=\sup_{\mathcal K\subset\mathcal B_r}
 \frac{\Leb_{2d}(\mathcal K)}{\Leb_{2d}(\mathcal B_r)},
\]
where $\mathcal K$ ranges over Borel unions of whole KAM tori
contained in $\mathcal B_r$.
The arithmetic constants may vary with the torus. We impose no
condition on the projection to the angles or on the marking.

The assertions of positive measure accumulation and density one
are, respectively,
\[
 \begin{array}{ll}
 \mathrm{(P)} & \exists\,r_0>0\quad\forall\,0<r<r_0,\quad m_H(r)>0,\\[2pt]
 \mathrm{(D)} & \displaystyle\lim_{r\downarrow0}m_H(r)=1 .
 \end{array}
\]

The local density in \(\mathrm{(D)}\) is computed using whole
tori, so an embedded torus contributes only in tubes that contain
its entire image. Forward Lyapunov stability of $\mathcal T_0$
means that for each sufficiently small $r$ there is a $\delta>0$
such that every trajectory starting in $\mathcal B_\delta$ stays
in $\mathcal B_r$ for all positive time. Its failure means that
initial conditions can approach $\mathcal T_0$ while their positive
orbits leave one fixed neighbourhood.

\emph{Markings and action integrals.}
For an embedding $K:\T^d\to T^*\T^d$ its marking is the
integer matrix induced by the angular projection on first
homology in the coordinate bases. If $K$ is Lagrangian,
$K^*\lambda_0$ is closed, where $\lambda_0=I\cdot d\theta$.
In the chosen basis its Liouville class has coordinates
\[
 c_j=\int_{\Gamma_j}K^*\lambda_0,\qquad
 \Gamma_j(t)=te_j\bmod\Z^d,\quad 0\le t\le1 .
\]
An exact symplectic map $Y$ satisfies $Y^*\lambda_0-\lambda_0=dS$
for a single valued function $S$, hence leaves these integrals
unchanged. For a parallel torus with identity marking they are the
components of its action.

\emph{Measurability.} Let $\mathcal K_r$ be the union
of all KAM tori contained in $\mathcal B_r$. We claim that
$\mathcal K_r$ is a countable union of compact sets.

Indeed, write the lift of an analytic parametrization as
\[
 K(\varphi)=(D\varphi+u(\varphi),J(\varphi)),\qquad
 D\in\Z^{d\times d},
\]
with $u,J$ periodic, and denote its translation vector by $\lambda$.
For integers $N>d$ restrict to the family
\[
 \begin{aligned}
& |D|+|\lambda|\le N,\qquad \lambda\in\DC(1/N,N),\\
& \sup_{|\operatorname{Im}\varphi|_\infty<1/N}(|u|+|J|)\le N,
     \qquad \sup_{\T^d}|J|\le r-1/N,\\
& \operatorname{dist}(K(\varphi),K(\psi))
      \ge N^{-1}\operatorname{dist}(\varphi,\psi)
          \qquad(\varphi,\psi\in\T^d).
 \end{aligned}
\]
The distances are the flat product distances on the quotient
spaces. Every analytic embedding satisfies the last condition
for some $N$, since the least singular value has a positive
minimum and pairs away from the diagonal form a compact set.
All the other bounds also hold eventually for an individual
torus. Given a sequence at fixed $N$, we can fix $D$ along a
subsequence, take a limit of $\lambda$ and use Montel's theorem
on the strip. The limit has the same bounds and convergence on
the real torus is in $C^1$. Both
\[
        \mathrm{D}K(\varphi)\lambda=X_H(K(\varphi)),\qquad
        K^*d(I\cdot d\theta)=0
\]
pass to the limit. The distance inequality preserves embedding.
It follows by evaluation on the compact parameter torus that the
union for this $N$ is compact. Exhaustion by $N$ proves the claim,
so that
\[
 m_H(r)=\frac{\Leb_{2d}(\mathcal K_r)}{\Leb_d(B_r)}.
\]
In particular $r^d m_H(r)$ is nondecreasing and left continuous,
since a compact torus inside an open tube lies in a smaller tube.

\subsection{Birkhoff normal form and frequency span}

We normalize formally by exact symplectic changes which fix
$\mathcal T_0$ pointwise and preserve the marking. At each
degree in $I$ the homological equation for the oscillatory part $g$
has the solution
\[
 \omega\cdot\partial_\theta u=g-\langle g\rangle,\qquad
 \widehat u(k)=\frac{\widehat g(k)}{2\pi i k\cdot\omega}
 \quad(k\ne0),\qquad \widehat u(0)=0 .
\]
The Diophantine bound absorbs the loss on a smaller angle strip
at each finite step. The remaining averages define the formal
Birkhoff normal form $N_H(I)$, whose uniqueness is recalled in
Section~\ref{sec:realization}. The twist condition is
\[
 \det\left(\int_{\T^d} \partial_I^2H(\theta,0)\,d\theta\right)
       =\det D^2N_H(0)\ne0 .
\]
With the multi-index convention of Section~1.2, set
\begin{equation}\label{eq:span}
 V_H=\Span_{\R}\{\partial_I^\alpha\nabla N_H(0):
                    \alpha\in\N^d\},\qquad \ell(H)=\dim V_H,
\end{equation}
where $\N=\{0,1,\ldots\}$, so that $\omega$ is included. An
equivalent way to measure the degeneracy is
\[
 V_H^\perp=\{a\in\R^d:a\cdot\nabla N_H\equiv0
                          \text{ formally}\},\qquad
 j=\dim V_H^\perp=d-\ell(H).
\]
Full span is the formal counterpart of the condition of
R\"ussmann \cite{R01} that the frequencies should lie in no
linear hyperplane. If $V_H=\R^d$, compactness gives a finite
order $b$ and a constant $\eta>0$ such that
\[
 \inf_{|a|=1}\max_{|\alpha|\le b}
       |a\cdot\partial_I^\alpha\nabla N_H(0)|\ge\eta .
\]
For $a=k/|k|$, this is the uniform transversality used to
estimate small divisors. When $V_H$ is proper, integer directions
can approach $V_H^\perp$ arbitrarily closely, even though the
Diophantine inequality excludes any nonzero integer vector in
$V_H^\perp$ itself.

In the counterterm method of Eliasson, Fayad and Krikorian
\cite[Corollaries 4.3 and 4.4]{EFK}, after a sufficiently high
finite normalization one solves an implicit equation for a
smooth map $\Omega$ of the action parameter $c$. For a fixed
Diophantine class containing $\omega$ the conclusions read
\[
 \begin{aligned}
 \Omega(c)+\Lambda(c,\Omega(c))&=0,\qquad
        \operatorname{Tay}_0\Omega=\nabla N_H,\\
 \Omega(c)\in\DC(\kappa,\sigma)&\ \Longrightarrow\
 \text{a KAM torus of frequency }\Omega(c).
 \end{aligned}
\]
Here $\kappa>0$ and $\sigma>d-1$ are chosen so that
$\omega\in\DC(\kappa,\sigma)$, $\Lambda$ is the counterterm and $\operatorname{Tay}_0$
denotes the full formal Taylor series.

The Taylor series and the admissible parameters in this formula
play different roles. The estimates for the Taylor series only
give derivatives at the origin. The arithmetic condition must
hold for the values of the actual map. In
Section~\ref{sec:mass} we check from the Liouville class that in
our example the admissible parameters all satisfy $c_{11}=0$.

\subsection{Zero measure in a fixed neighbourhood}
For Theorems~\ref{thm:exclusion} and~\ref{thm:spectrum} we take $d=12$. Write
$\xi=2^{1/12}$, $\beta=\xi^3$, $u=(1,\beta,\beta^2,\beta^3)$ and set
\begin{equation}\label{eq:special-bnf}
 \begin{aligned}
 &\omega=(u,\xi u,\xi^2u),\qquad v=(0,u,0),\quad
       s=I_{11},\quad z=I_{12},\\
 &H_0(I)=\omega\cdot I+s\,v\cdot I+s^2 I_9 .
 \end{aligned}
\end{equation}
The entries of $\omega$ are a permutation of the first twelve powers
of $\xi$, starting with $1$. The polynomial $X^{12}-2$ is Eisenstein
at two. Taking the norm of the nonzero algebraic integer $k\cdot\omega$
and bounding its other eleven conjugates by $C|k|_1$ gives
\begin{equation}\label{eq:alg}
 |k\cdot\omega|\ge\gamma |k|_1^{-11}\qquad(0\ne k\in\Z^{12}).
\end{equation}
We may take any $\tau>11$ in \eqref{eq:general}, decreasing
$\gamma$ if necessary.

Our first result locates every nearby torus with rationally
independent dynamics. This stronger assertion gives a measure
bound without a choice of parametrization.

\begin{main}\label{thm:exclusion}
There is a real analytic Hamiltonian satisfying \eqref{eq:general}
with $N_H=H_0$ for which the following holds on some $\mathcal B_\epsilon$.
Every $C^1$ embedded $12$-torus contained in $\mathcal B_\epsilon$ whose
flow is $C^1$ conjugate to a rationally independent translation
lies in the hyperplane $I_{11}=0$. The KAM tori in this neighbourhood
are precisely
\[
 \T^{12}\times\{I\},\qquad |I|<\epsilon,\qquad I_{11}=0,
 \qquad \omega+(v\cdot I)e_{11}\ \text{Diophantine}.
\]
In particular $m_H(r)=0$ for every $0<r\le\epsilon$.
\end{main}

For a direct comparison with \cite{EFK} put
$V_b=\Span\{\partial^\alpha\nabla N_H(0):|\alpha|<b\}$.
In this example
\[
 \begin{aligned}
& \nabla H_0(I)=\omega+sv+s^2e_9+(v\cdot I+2sI_9)e_{11},\\
& D^2H_0(0)=v e_{11}^T+e_{11}v^T,\\
& V_1=\R\omega,\quad V_2=\Span\{\omega,v,e_{11}\},\\
& V_3=V_H=\Span\{\omega,v,e_{11},e_9\}.
 \end{aligned}
\]
The Hessian has rank two, whereas $\ell(H)=4$. Theorem B of
\cite{EFK} gives a variety of dimension $20$. In the original
coordinates consider the inclusions
\[
 \mathcal B_\epsilon\cap\{s=v\cdot I=0\}
 \ \subset\ \mathcal B_\epsilon\cap\{s=0\}
 \ \subset\ \mathcal B_\epsilon .
\]
The first set already has dimension $22$ and is foliated by
tori of frequency $\omega$. The middle set has dimension $23$
and is covered up to relative measure zero by KAM tori. Since
all local KAM tori lie in this set, their union has zero
$24$-dimensional measure. Whether the same phenomenon can
occur for $d=3$ and $\ell(H)=2$ remains open here.

\subsection{Prescribed densities and finite divisor tests}

For a measurable set $S\subset(-1/4,1/4)$ define the section average
\begin{equation}\label{eq:section-avg}
 D_S(r)=\frac{\Leb_{12}\{I\in B_r^{12}:I_{11}\in S\}}{\Leb_{12}(B_r^{12})}
 =\frac{\int_{-r}^r \mathbf{1}_S(t)(r^2-t^2)^{11/2}\,dt}
 {\int_{-r}^r(r^2-t^2)^{11/2}\,dt}.
\end{equation}

The next result prescribes the relative volume to any fixed algebraic
order while keeping every coefficient of the normal form unchanged.

\begin{main}\label{thm:spectrum}
Given any measurable $S\subset(-1/4,1/4)$ and any integer $L\ge2$,
there is a real analytic Hamiltonian with $N_H=H_0$ such that
\begin{equation}\label{eq:profile-main}
             m_H(r)=D_S(r)+O(r^L).
\end{equation}
The Hamiltonians here and in Theorem~\ref{thm:exclusion} can all
be chosen forward Lyapunov unstable. For each prescribed integer
$M$ and each $\varepsilon>0$ they may be chosen to satisfy
\[
 H-H_0=O(|I|^{M+1}),\qquad
 \|H-H_0\|_{\mathcal U}<\varepsilon
\]
on a fixed complex neighbourhood $\mathcal U$ of $\mathcal T_0$,
where the norm is the supremum norm.
\end{main}

The section averages also determine which sets can occur as
limits along sequences of shrinking tubes.

\begin{corollary}\label{cor:lim}
With the same polynomial $H_0$ as formal normal form, the possible
sets of limit points of $m_H(r)$ at zero are exactly the nonempty
closed intervals in $[0,1]$. Every such interval occurs for a
forward Lyapunov unstable torus. One may also have $m_H(r)>0$
at every small radius and $m_H(r)\to0$.
\end{corollary}

In particular, $H_0$ itself and the example of
Theorem~\ref{thm:exclusion} occupy opposite ends of the range.
The integrable system has $m_{H_0}(r)=1$ since each nonzero integral
combination of its frequencies is a polynomial of degree at most
two with the lower bound \eqref{eq:alg} at zero. We give the
corresponding measure argument in Section~\ref{sec:mass}.

Choosing $S=(-1/4,1/4)$ gives \(\mathrm{(D)}\) together with
escape from a fixed tube. Choosing $S=\varnothing$ only gives
$m_H(r)=O(r^L)$. Such a bound cannot imply the conclusion of
Theorem~\ref{thm:exclusion}, since the error could accommodate
a small positive measure at every radius. Indeed, in the proof
of Corollary~\ref{cor:lim} we obtain $m_H(r)\asymp r$ by choosing
$D_S(r)\asymp r$ and $L=2$. Thus \(\mathrm{(P)}\) can hold
even when the limiting density is zero.

There is a further distinction between testing finitely many
divisors and testing all divisors. A translation torus below means
an analytic invariant Lagrangian torus parametrized so that the flow
is a translation, allowing resonances. We use parametrizations
whose projections to the original angles are homotopic to the
identity. In the next result $\Lambda$ denotes the prescribed
Fourier cutoff, independently of the counterterm in Section~2.2.
The example separates a finite arithmetic test from rational
independence even on a set of relative measure tending to one.

\begin{corollary}\label{cor:cutoff}
Fix a nonincreasing function $\Lambda:(0,1)\to[1,\infty)$ and
an integer $L\ge2$. The example of Theorem~\ref{thm:exclusion}
can be chosen so that, for some $\kappa>0$, $\sigma>11$ and all
sufficiently small $r$, a Borel union of whole translation tori
occupies a fraction at least $1-Cr^L$ of $\mathcal B_r$.
On each of these tori the frequency $\nu$ satisfies
\[
 |k\cdot\nu|\ge\kappa |k|_1^{-\sigma}
 \qquad (k\in\Z^{12},\ 0<|k|_1\le\Lambda(r)),
\]
yet the lattice $\{k\in\Z^{12}:k\cdot\nu=0\}$ has rank one.
Every orbit on each such torus is dense in an analytic
$11$-torus on which the flow is Diophantine.
\end{corollary}

The cutoff can grow arbitrarily fast as $r$ tends to zero.
The Hamiltonian is chosen after the function $\Lambda$ is given,
and is then fixed for all radii.
For the tori of this corollary, every orbit closure loses exactly
one dimension. Hence even the measure of points on actual
translation tori with uniformly controlled divisors up to
$\Lambda(r)$ can give a misleading estimate of $m_H(r)$.

If all divisors with $0<|k|_1\le K$ satisfy
$|k\cdot\nu|\ge\kappa |k|_1^{-\sigma}$, then a frequency change
$\Delta$ with $|\Delta|\le\tfrac12\kappa K^{-\sigma-1}$ preserves
these bounds with constant $\kappa/2$ on the same range. Indeed
$|k\cdot\Delta|\le |k|_1|\Delta|$ there. The corollary shows
that exact resonances at larger orders can occupy most of the
tube even under this finite control.

\subsection{Density and stability for affine divisors}

Here the dimension is $d=n+m$, $m\ge1$, $n\ge m+2$. Let $A\in\Z^{n\times m}$
have rank $m$, and take $(\alpha,\beta)\in\DC(\gamma,\tau)$ with $\tau>d-1$.
The variables are $(q,\varphi)\in\T^n\times\T^m$ and
$(x,s)\in\R^n\times\R^m$. Consider
\begin{equation}\label{eq:class}
 H=\alpha\cdot x+\beta\cdot s+x^TAs+f(q,s),\qquad
 f(q,s)=\sum_{k\in\Z^n} f_k(s)e^{2\pi i k\cdot q}=O(|s|^2)
\end{equation}
with $f$ real analytic. Put $D_k(s)=k\cdot(\alpha+As)$.

For these Hamiltonians the last $m$ actions are constant. The
following criterion relates stability to the vanishing of each
Fourier coefficient on its own resonant hyperplane, while the
measure estimate holds for every potential in the class.

\begin{main}\label{thm:affine}
For every fixed $f$ in \eqref{eq:class} one has
\[
 N_H=\alpha\cdot x+\beta\cdot s+x^TAs+f_0(s),\qquad
 \ell(H)=2m+1.
\]
For every sufficiently small $r>0$ there is a Borel union of
whole KAM tori in $\mathcal B_r$ of
relative volume at least $1-Cr$, all with frequencies in
$\DC(r^2,\tau)$. The following conditions are equivalent.
\begin{enumerate}[label=\textup{(\roman*)},leftmargin=2em]
\item The zero section is forward Lyapunov stable.
\item For some $\delta>0$, simultaneously for all $0\ne k\in\Z^n$
and all real $|s|<\delta$,
\begin{equation}\label{eq:cancellation}
                  D_k(s)=0\quad\Longrightarrow\quad f_k(s)=0.
\end{equation}
\item An analytic exact symplectic change defined near the zero
section and fixing it pointwise conjugates $H$ to $N_H$.
\end{enumerate}
If these conditions hold, $|x(t)-x(0)|\le C|s(0)|^2$ for all $t\in\R$
and all sufficiently small initial actions. If they fail,
there are trajectories with $x_j(0)=0$, $s_j\to0$ and
$\lim_{t\to+\infty}x_j(t)/t\ne0$ in the affine extension to all $x$.
\end{main}

For the first construction in \cite[(5.1), Theorem 1]{FF}
with $d\ge4$ and Diophantine $\omega$, the parameters in
\eqref{eq:class} are $m=1$ and $A=e_1$, and the potential
has zero average. The density conclusion is independent of the
choice of resonant modes used to obtain drift. Theorem~\ref{thm:affine}
uses the affine dependence on $x$ in the Hamiltonian itself.
For $d=3$ the span of $\nabla\widehat N$ at a Diophantine torus
is $\R^3$, so \cite[Theorem C]{EFK} already gives density one.

\section{Interpolation with integer divisors}\label{sec:poles}

We use the vectors $\omega,v$ in \eqref{eq:special-bnf} and fix
an integer $\mu\ge3$. We make $\omega_{12}+F(s)$
rational on prescribed intervals by using a correction $F$ all of
whose derivatives at zero vanish. In Section~\ref{sec:realization}
a quadratic Poisson bracket produces the factor $s^{2\mu}$ in
\eqref{eq:F-profile}. To obtain a constant $b$ after this
multiplication we interpolate the function $b/s^{2\mu}$ on a
disc that misses the origin. On the exterior of a slightly larger
disc we interpolate zero.

Two restrictions arise from the Hamiltonian. Each denominator must
be an integer combination of the entries of $\omega+sv+s^2e_9$.
Moreover, the numerator has to be exponentially small in the length
of that integer vector. We first give the interpolation estimates
in terms of the leading coefficient of the denominator. We then
choose the integer vectors so that their lengths are comparable
to this coefficient.

\subsection{Two circles of poles}
For a fixed interval with centre $a$ and half-length $R$, the
margin $g$ determines the two transition intervals. We will allow
$g$ to be arbitrarily small compared with $R$. The starting scale
may depend on both of them. The coefficient estimate in the next
lemma is uniform once this scale has been chosen.

\begin{lemma}
\label{lem:barrier}
Fix an integer $\mu\ge1$, a real $a$, a radius $0<R<|a|$ with
$|a|+R<1$, and
\[
 0<g<\tfrac14\min(R,|a|-R,1-|a|-R).
\]
For $n\ge0$ put
\[
 p_n=8^np_0,\qquad N_n=2\lfloor p_n^{3/2}/2\rfloor,\qquad
 d_n=g2^{-n}.
\]
At stage $n$ use the circles with centre $a$ and radii
\[
 r_n^-=R-g+3d_n/4,\qquad r_n^+=R+g-3d_n/4 .
\]
For each circle suppose we have $N_n/2$ real quadratic polynomials
\[
 L_i(s)=D_i+B_i s+p_n s^2
\]
whose roots, counted together and in conjugate pairs, lie within
$C_* p_n^{-2}$ of the respective points
\[
 a+r_n^\pm\exp\big((2j+1)\pi i/N_n\big),\qquad 0\le j<N_n .
\]
Here $C_*>0$ is fixed. For every sufficiently large integer $p_0$ and
every sufficiently small real $b$ depending on $p_0,a,R,g,\mu$ there
are real numbers $A_i,C_i$ such that
\begin{align}
 |A_i|+|C_i|&\le e^{-p_n} \quad\text{at stage } n,\notag\\
 \sum_i\frac{A_i+C_i s}{L_i(s)}
   &=
 \begin{cases}
 b/s^{2\mu},& |s-a|\le R-g,\\
 0,& |s-a|\ge R+g.
 \end{cases}\label{eq:barrier}
\end{align}
The sum runs over both circles at all stages. The identities hold
for complex $s$ in the indicated regions. The series and all of its
real derivatives converge uniformly on $[-1,1]$. Every root at stage
$n$ has imaginary part of modulus at least $p_n^{-2}$.
\end{lemma}

\begin{proof}
\emph{Estimates on a single circle.}
Write $p=p_n$, $N=N_n$ and let $r$ be either $r_n^-$ or $r_n^+$.
For the moment use the variable $w=(s-a)/r$. In this variable
the roots $\zeta_j$ satisfy
\[
 |\zeta_j-\xi_j|\le\Delta,\qquad
 \xi_j=\exp((2j+1)\pi i/N),\qquad
 \Delta=\frac{C_*}{R-g}\,p^{-2}.
\]
The $\xi_j$ are the roots of $w^N+1$. The evenness of $N$ and
the half-step shift of their arguments give
\[
 |\operatorname{Im}(a+r\zeta_j)|
 \ge (R-g)\sin(\pi/N)-C_*p^{-2}\ge p^{-2}
\]
for large $p_0$. In fact $N\le p^{3/2}$ and $\sin(\pi/N)\ge2/N$.
Distinct target points are at distance at least $2\sin(\pi/N)$
in the $w$ coordinate, so all roots are simple.

We use the splitting of the perturbed polynomial into its lower
and upper powers,
\[
 P(w)=\prod_{j=0}^{N-1}(w-\zeta_j)=\sum_{j=0}^N a_jw^j,\qquad
 P_<(w)=\sum_{j<N/2}a_jw^j .
\]
In the unperturbed case $P_</P=1/(1+w^N)$. The splitting retains
exponential accuracy on either side of the circle even though
the perturbations of the points are only polynomially small.
To prove this, first note that
\[
 \sum_{j=0}^{N-1}\frac1{|w-\xi_j|}\le C N\log(2N)
       \qquad\big(\big||w|-1\big|\ge1/N\big).
\]
Indeed, for $1/2\le |w|\le2$, writing $\vartheta_j\in[-\pi,\pi]$
for the difference of the arguments modulo $2\pi$ gives
\[
 |w-\xi_j|^2=(|w|-1)^2+4|w|\sin^2(\vartheta_j/2)
       \ge N^{-2}+c\vartheta_j^2 .
\]
Each interval of length $2\pi/N$ in $|\vartheta_j|$ contains at
most four indices. Summation gives the stated bound. Outside
this annulus all distances are at least $1/2$.

As $N\Delta\log(2N)\to0$, for large $p_0$ all the factors in
\[
 \frac{P(w)}{w^N+1}
 =\prod_{j=0}^{N-1}\left(1+\frac{\xi_j-\zeta_j}{w-\xi_j}\right)
\]
differ from one by less than $1/2$ on the indicated set. The
absolute value of the logarithm of the modulus of the product
is at most $2\Delta\sum_j |w-\xi_j|^{-1}=o(1)$. The same argument
applies to
\[
 \frac{P'(\zeta_j)}{N\xi_j^{N-1}}
 =\prod_{i\ne j}\left(1+
       \frac{(\zeta_j-\xi_j)-(\zeta_i-\xi_i)}{\xi_j-\xi_i}\right),
\]
because $|\xi_j-\xi_i|=2\sin(\pi |j-i|/N)$ and the sum of the
reciprocals over $i\ne j$ is $O(N\log(2N))$. Thus
\begin{align*}
 |P(w)|&\asymp |w^N+1| &&\big(\big||w|-1\big|\ge1/N\big),\\
 |P'(\zeta_j)|&\asymp N &&(0\le j<N).
\end{align*}

Cauchy's estimate on $|w|=1+1/N$ gives $|a_j|\le C$, since
$(1+1/N)^N\le e$. Define
\[
 S_-=\frac{P_<}{P},\qquad S_+=\frac{P-P_<}{P}.
\]
The roots occur in conjugate pairs, so $S_\pm$ have real
coefficients. Since $(1+\Delta)^N\le e^{N\Delta}$, their residues
satisfy
\[
 \left|\operatorname{Res}_{\zeta_j} S_\pm\right|
 =\frac{|P_<(\zeta_j)|}{|P'(\zeta_j)|}
 \le \frac{C N(1+\Delta)^N}{c N}\le C'.
\]
For $1/N\le h<1/4$ we have
\begin{equation}\label{eq:barrier-switch}
 \sup_{|w|\le1-h}|S_+(w)|
  +\sup_{|w|\ge1+h}|S_-(w)|
 \le C N e^{-cNh}.
\end{equation}
In the first region $|P(w)|\ge c(1-e^{-1})$ and
$|P-P_<|\le CN(1-h)^{N/2}$. In the second region
$|P(w)|\ge c'|w|^N$ since $(1+1/N)^N\ge2$, whereas
$|P_<(w)|\le CN|w|^{N/2}$. These estimates give
\eqref{eq:barrier-switch} by $\log(1+h)\ge h/2$.

\emph{The two residuals.}
At the start of stage $n$ the closed sets carrying the data are
\begin{align*}
 K_n^-&=\{s:|s-a|\le R-g+d_n\},\\
 K_n^+&=\{s:|s-a|\ge R+g-d_n\}\cup\{\infty\}.
\end{align*}
The functions $F_-,F_+$ are holomorphic on neighbourhoods of
$K_n^-,K_n^+$ respectively, have real symmetry, and satisfy
\[
 F_+(\infty)=0,\qquad
 \epsilon_n=\max\big\{\sup_{K_n^-}|F_-|,\sup_{K_n^+}|F_+|\big\}.
\]
Initially $F_-=b/s^{2\mu}$ and $F_+=0$. Since $R<|a|$, the first
function is holomorphic near $K_0^-$. The two data are prescribed
separately even at $n=0$, when the two boundaries coincide.
At each stage we subtract the same rational function from both
data and pass to the smaller sets $K_{n+1}^\pm$.

Write $d=d_n$. We can take $p_0$ so large that for all $n$
\[
 C_*p_n^{-2}<d/16,\qquad
 1/N_n\le d/(8r_n^\pm)<1/4 .
\]
Indeed $p_n^2d_n=g p_0^2\,32^n$, $N_n d_n\asymp
g p_0^{3/2}(8^{3/2}/2)^n$, and $g<R/4$.
The radial distances from $a$ of the poles assigned to each
circle differ from $r_n^\pm$ by at most $d/16$. The boundaries
of $K_n^-$ and $K_{n+1}^-$ have radii $r_n^-+d/4$ and
$r_n^{-}-d/4$, respectively. For $K_n^+$ and $K_{n+1}^+$ these
radii are $r_n^+-d/4$ and $r_n^++d/4$. In particular each group
of poles lies in the interior of its data set and outside both
sets for the next stage.

Use $S_-$ from the inner circle and $S_+$ from the outer circle,
with the corresponding changes of variable, and put
\[
 W_-(s)=S_-\big((s-a)/r_n^-\big),\qquad
 W_+(s)=S_+\big((s-a)/r_n^+\big).
\]
For each sign let $Z_\pm$ be the group of poles in the original
coordinate and set
\[
 U_\pm(s)=\sum_{\zeta\in Z_\pm}
       \frac{\lambda_\zeta}{s-\zeta},\qquad
 \lambda_\zeta=F_\pm(\zeta)\operatorname{Res}_{\zeta} W_\pm .
\]
The change of variable multiplies residues by $r_n^\pm<1$.
Thus $|\lambda_\zeta|\le C\epsilon_n$, and the residues at
conjugate points are conjugates.

\emph{The contour integrals.}
Let $\Gamma_-$ have radius $r_n^-+d/8$ and positive orientation.
Let $\Gamma_+$ have radius $r_n^+-d/8$ and negative orientation.
Both circles are centred at $a$. Define
\[
 J_\pm(s)=\frac{1}{2\pi i}
          \int_{\Gamma_\pm}\frac{F_\pm(z)W_\pm(z)}{z-s}\,dz.
\]
The interior of $\Gamma_-$ contains $Z_-$ and $K_{n+1}^-$.
The exterior of $\Gamma_+$ contains $Z_+$ and $K_{n+1}^+$.
To integrate on this exterior, truncate at a large circle with
positive orientation and let its radius tend to infinity. The
integrand there is $O(|z|^{-2})$ since $W_+(\infty)=1$ and
$F_+(\infty)=0$. At each pole $\zeta$ the contribution is
$\lambda_\zeta/(\zeta-s)$. Consequently, for finite $s$,
\begin{align*}
 J_\pm(s)&=F_\pm(s)W_\pm(s)-U_\pm(s)
                      &&(s\in K_{n+1}^\pm),\\
 J_\pm(s)&=-U_\pm(s) &&(s\in K_{n+1}^\mp).
\end{align*}
The identities extend to infinity by continuity.

The distance from either contour to either next set is at least
$d/8$. Indeed the distance to its own next boundary is $3d/8$
and the distance to the opposite one is $2g-11d/8\ge5d/8$.
On $\Gamma_\pm$ we apply \eqref{eq:barrier-switch} with
$h=d/(8r_n^\pm)$. On $K_{n+1}^\pm$ the same estimate applies
to $1-W_\pm$. As $r_n^\pm<1$, it follows that
\[
 \sup_{\Gamma_\pm}|W_\pm|+
 \sup_{K_{n+1}^\pm}|1-W_\pm|\le C N_n e^{-cN_nd_n}.
\]
The lengths of the contours are bounded, whence
\[
 \sup_{K_{n+1}^-\cup K_{n+1}^+}|J_\pm|
 \le C d_n^{-1}N_ne^{-cN_nd_n}\epsilon_n .
\]
On $K_{n+1}^\pm$ the next residual is exactly
\[
 F_\pm-U_{-}-U_{+}=F_\pm(1-W_\pm)+J_-+J_+ .
\]
Both residuals are holomorphic near their new sets, have real
symmetry and the exterior one still vanishes at infinity. We have
proved the recurrence
\[
 \epsilon_{n+1}\le C d_n^{-1}N_ne^{-cN_nd_n}\epsilon_n .
\]

\emph{Choice of scale and summation.}
The two estimates
\[
 \frac{N_nd_n}{p_n}\asymp g\sqrt{p_0}\,(\sqrt2)^n,\qquad
 d_n^{-1}N_n\le g^{-1}p_n^{11/6}
\]
show that one increase of $p_0$ makes
$cN_nd_n-\log(Cd_n^{-1}N_n)\ge40p_n$ for all $n$. We may
therefore take any real $b$ with
\[
 \epsilon_0=\frac{|b|}{(|a|-R)^{2\mu}}\le e^{-4p_0}.
\]
If $\epsilon_n\le e^{-4p_n}$, then
$\epsilon_{n+1}\le e^{-44p_n}\le e^{-4p_{n+1}}$ since
$p_{n+1}=8p_n$. This proves the bound at every stage.

For a conjugate pair with $L_i(s)=p_n(s-z)(s-\bar z)$, we have
\[
 \frac{\lambda}{s-z}+\frac{\bar\lambda}{s-\bar z}
 =\frac{p_n\big(2\operatorname{Re}(\lambda)s
              -2\operatorname{Re}(\lambda\bar z)\big)}{L_i(s)}.
\]
This defines real $A_i,C_i$ satisfying
$|A_i|+|C_i|\le C p_n\epsilon_n\le e^{-p_n}$ since $|z|\le2$.
On each of the two target sets in \eqref{eq:barrier} the distance
to any pole at stage $n$ is at least $d_n/2$. The sum of the
absolute values of all polar parts on either set is bounded by
$C\sum_n N_n\epsilon_n/d_n<\infty$. The partial sum through
stage $n$ differs from the prescribed datum there by at most
$\epsilon_{n+1}$, proving both identities.

Finally, on the entire real axis the derivative of order $j$ of a
polar part has modulus at most $Cj!\epsilon_n p_n^{2(j+1)}$
by the lower bound on the imaginary parts. There are $2N_n$ such
terms per stage. Their derivative series converges absolutely
and uniformly for every fixed $j$.
\end{proof}

\subsection{Approximating both coefficients}
Each quadratic divisor requires two simultaneous approximations. Its scalar product with $v$ prescribes the
linear term of a divisor. Its scalar product with $\omega$
prescribes the constant term. With the block structure in
\eqref{eq:special-bnf} we can adjust the latter without changing
the former.

\begin{lemma}\label{lem:place}
Write $w(s)=\omega+sv+s^2e_9$. For each pair of target conjugate
points of Lemma~\ref{lem:barrier}, at scale $p=p_n$, the polynomial
can be taken to be
\begin{equation}\label{eq:placed}
 L_i(s)=k_i\cdot w(s),\quad
 k_i=(m_i,n_i,p,1,0,0),\quad m_i,n_i\in\Z^4,\quad |k_i|_1\le Cp .
\end{equation}
The constants $C,C_*$ are independent of the circles.
For a countable collection of instances of Lemma~\ref{lem:barrier}
all $k_i$ can be made distinct and every $p$ even.
\end{lemma}

\begin{proof}
\emph{A lattice covering estimate.}
Recall that $\beta=2^{1/4}$ and $u=(1,\beta,\beta^2,\beta^3)$.
The number $\beta$ has degree four by Eisenstein's criterion.
For $0\ne h\in\Z^4$, the norm of $h\cdot u$ in $\mathbb Q(\beta)$
is a nonzero integer. Each of the other three conjugates has
modulus bounded by $C|h|_1$. In particular
\[
 |h\cdot u|\ge c |h|_1^{-3}.
\]
For $T\ge1$ consider the lattice
\[
 \mathcal L_T=\{(T^3 h\cdot u,h_2/T,h_3/T,h_4/T): h\in\Z^4\}.
\]
The triangular defining matrix has determinant $T^3T^{-3}=1$.
Writing $v_T(h)$ for the displayed vector, we have
\[
 \begin{aligned}
 |v_T(h)|\le1
 &\Longrightarrow \max_{2\le j\le4}|h_j|\le T,\quad
 |h_1|\le T^{-3}+(\beta+\beta^2+\beta^3)T\\
 &\Longrightarrow |h|_1\le C T .
 \end{aligned}
\]
For $h\ne0$ in this range,
$|v_T(h)|\ge T^3|h\cdot u|\ge cT^3(CT)^{-3}=c_0>0$.

Let $\lambda_1\le\lambda_2\le\lambda_3\le\lambda_4$ be the
successive minima, so that $\lambda_j$ is the least radius
of a ball about zero containing $j$ independent lattice vectors. Minkowski's second
theorem gives
\[
 \lambda_1\lambda_2\lambda_3\lambda_4
 \le 2^4/\Leb_4(B_1^4).
\]
Since $\lambda_1\ge\min(1,c_0)$, we obtain
$\lambda_4\le16/(\Leb_4(B_1^4)\lambda_1^3)$.
Choose four independent
lattice vectors $v_1,\ldots,v_4$ of length at most $\lambda_4$.
Writing any point of $\R^4$ in this real basis and rounding its
coefficients to the nearest integers gives a lattice point at
distance at most $\frac12\sum_j |v_j|\le C$. This argument uses
only the sublattice generated by the four vectors.

Apply the covering estimate to $(T^3y,0,0,0)$. For every $y\in\R$
there exists $h\in\Z^4$ with
\[
 |h\cdot u-y|\le CT^{-3},\qquad
 \max_{2\le j\le4}|h_j|\le CT,\qquad |h_1|\le |y|+C'T .
\]
In particular $|h|_1=O(p)$ when $T=p$ and $|y|=O(p)$.

\emph{Placement and simplicity.}
For the vector in \eqref{eq:placed} the divisor is
\[
 L_i(s)=ps^2+(n_i\cdot u)s+
     m_i\cdot u+\xi n_i\cdot u+\xi^2(p+\beta).
\]
Take a target $x+it$ in the upper half plane. Its modulus is less
than one since $|a|+R+g<1$. With $T=p$, apply the covering estimate
first to $-2px$ and then to
\[
 p(x^2+t^2)-\xi n_i\cdot u-\xi^2(p+\beta).
\]
Both arguments have modulus at most $Cp$. This produces $n_i$
and $m_i$ with $|n_i|_1+|m_i|_1\le C'p$ and
\[
 L_i(s)/p=(s-x)^2+t^2+\eta_1s+\eta_0,\qquad
 |\eta_1|+|\eta_0|\le C p^{-4}.
\]
Completing the square gives the roots
\[
 x-\eta_1/2\ \pm\ i\sqrt{t^2+\eta_0+x\eta_1-\eta_1^2/4}.
\]
Even for the targets nearest the real axis we have
\[
 t^2\ge (R-g)^2\sin^2(\pi/N_n)
      \ge 4(R-g)^2 p^{-3}.
\]
After increasing $p_0$ depending on $R,g$, the perturbation in
the square root has modulus at most $t^2/2$. The inequality
$|\sqrt A-\sqrt B|\le\sqrt{|A-B|}$ for $A,B\ge0$ now bounds
both root errors by $C_*p^{-2}$ with an absolute $C_*$. The
dependence on the interval enters only through the threshold
for $p_0$.

At a given scale the spacing on either circle is at least
$2(R-g)\sin(\pi/N_n)$ and the two circles are separated by
$2g-3d_n/2\ge g/2$. The error discs are therefore disjoint for
large $p_0$. Distinct pairs of targets at this scale give distinct
vectors. For a countable collection of intervals choose in
succession $p_0=2b_0$ with $b_0$ a new positive odd integer as
large as required. In $p_n=2^{3n+1}b_0$ the odd part determines
the interval, and the exponent of two determines the stage.
Thus different scales use different ninth components of $k_i$,
all of them even.
\end{proof}

\subsection{The frequency correction}
Consider a countable collection of intervals with centres $a$,
half-lengths $R$ and margins $g$ as in Lemma~\ref{lem:barrier}.
We call $|s-a|\le R-g$ the core and $|s-a|<R+g$ the enlarged
interval. Use Lemma~\ref{lem:place} to fix all the polynomials,
taking the initial scale for each interval sufficiently large
for both lemmas. With the scale and the polynomials fixed, we may
still make the nonzero datum for that interval arbitrarily small.
Choose
\begin{equation}\label{eq:b-choice}
 b=-\frac{P\omega_1+Q\omega_{12}}{Q},\qquad P\in\Z,\quad Q\in\Z_{>0} .
\end{equation}
Since $\omega_1=1$ and $\omega_{12}$ is irrational, choosing $P$
nearest to $-Q\omega_{12}$ gives $0<|b|\le1/(2Q)$. Thus the
restriction $|b|\le (|a|-R)^{2\mu}e^{-4p_0}$ leaves arbitrarily
large choices of $Q$. In particular we can impose further smallness
conditions on $|b|$ without changing the Fourier indices.

Let $i$ run over all the quadratics just chosen, with coefficients
supplied separately on each interval by \eqref{eq:barrier}, and put
\begin{equation}\label{eq:F-profile}
 F(s)=s^{2\mu}\sum_i\frac{A_i+C_i s}{L_i(s)}.
\end{equation}
For one interval its contribution to $F$ is $b$ on the core and
zero outside the enlarged interval. In particular, where $s$
belongs to a core and to no other enlarged interval,
\[
 P\omega_1+Q(\omega_{12}+F(s))=0.
\]
No prescription of the sum is needed in the overlaps of enlarged
intervals.

We justify the regrouping even when infinitely many intervals
accumulate at zero. At a given value of $p$ there are at most
$p^{3/2}$ quadratics. If $\zeta,\bar\zeta$ are the roots of one
of them then, on the real line,
\[
 L_i(s)=p\big((s-\operatorname{Re}\zeta)^2+
                 (\operatorname{Im}\zeta)^2\big)\ge p^{-3}.
\]
The factorization into linear factors gives, for real $s$,
\[
 \left|\frac{d^j}{ds^j}\frac1{L_i(s)}\right|
 \le \frac{j!}{p}\sum_{h=0}^{j}
  \frac{1}{|s-\zeta|^{h+1}|s-\bar\zeta|^{j-h+1}}
 \le (j+1)!\,p^{2j+3}.
\]
Together with $|A_i|+|C_i|\le e^{-p}$, this proves absolute
convergence in $C^j([-1,1])$ for every $j$. Each interval
contributes zero on $|s|<|a|-R-g$. Although these neighbourhoods
can shrink to zero, we may group the derivative series at zero
by interval to obtain
\[
 F^{(j)}(0)=0\qquad(j\ge0).
\]
The two limiting circles of the prescribed pole locations separate
the inner and outer complex regions in Lemma~\ref{lem:barrier}.
No holomorphic continuation between the regions was used.

The following estimate quantifies the regularity that remains
after summing the polar parts.

\begin{remark}
The correction obeys an explicit Gevrey estimate
\[
 \sup_{[-1,1]}|F^{(j)}|\le C^{j+1}(j!)^3 .
\]
Indeed the absolute value of either residue of
$(A_i+C_i s)/L_i(s)$ is bounded by
\[
 \frac{|A_i|+2|C_i|}{p|\zeta-\bar\zeta|}\le C p e^{-p}.
\]
For the sum in \eqref{eq:F-profile} before multiplication by
$s^{2\mu}$ the $j$th derivatives have absolute sum at most
\[
 Cj!\sum_{p\ge1}p^{2j+5}e^{-p}
 \le Ce j!\int_0^\infty x^{2j+5}e^{-x}\,dx
 =Ce j!(2j+5)! .
\]
The inequality follows by integrating on $[p,p+1]$ for every $p$.
Now $(2j)!\le4^j(j!)^2$, and $(2j+5)^5$ is bounded by a constant
to the power $j+1$. The product rule with the fixed polynomial
$s^{2\mu}$ preserves the bound after increasing $C$.

This estimate permits flatness at zero even when the prescribed
values are nonzero on a sequence of cores tending to zero. The
finite ray hypothesis in \cite[Theorem 2]{GvSmonogenic} is not
part of the interpolation construction.
\end{remark}

\subsection{The span of an implicit frequency graph}

We give a consequence of the interpolation which explains why
the span of an implicit map requires separate control. This
subsection can be omitted in reading the proof of the main
theorems.

We use the terminology of Garay and van Straten for implicit
graphs on decreasing domains and specify the hypotheses here.
Work with $x,y\in\C^2$ and a decreasing sequence of closed
products $X_n=\C^2\times V_n$, each the closure of its interior,
with $0\in\operatorname{int}X_n$ for every finite $n$.
Write $V_\infty=\bigcap_n V_n$ and $X_\infty=\bigcap_n X_n$.
For a series
\[
                 f(x,y)=\sum_{I\in\N^2}a_I(y)x^I
\]
we use $x^I=x_1^{I_1}x_2^{I_2}$ and $|I|=I_1+I_2$.
The coefficients are holomorphic germs at the origin in $y$.
In our example they are holomorphic near $V_{|I|}$ and, for
some $r>0$ and every multi-index $\alpha$,
\[
             \sum_I r^{|I|}\sup_{V_\infty}
                     |\partial_y^\alpha a_I|<\infty .
\]
For $f(0,0)=0$ with $f_y(0,0)$ invertible, a Birkhoff function
is a smooth germ $B:(\C^2,0)\to(\C^2,0)$ satisfying the equality
of set germs
\[
 (\Gamma_B\cap X_\infty,0)
    =(\{(x,y)\in X_\infty:f(x,y)=0\},0).
\]
For an analytic germ $B$ with $B(0)=0$, a linear functional
which annihilates every derivative at zero also annihilates
the image germ. The following example shows why the coefficient
bounds above do not suffice for this conclusion.

\begin{proposition}\label{prop:implicit}
There are $X$ and $f$ as above with $f_y(0,0)=\mathrm{Id}$
which admit a smooth Birkhoff function and for which every such
function satisfies
\[
 \Span_{\C}\{\partial^\alpha B(0):\alpha\in\N^4\}=\C e_1,\qquad
 \Span_{\C}B(W)=\C^2
\]
for every sufficiently small neighbourhood $W$ of zero.
Here the derivatives are taken in the four real coordinates.
\end{proposition}

\begin{proof}
Choose disjoint closed intervals
$[a_j-R_j-g_j,a_j+R_j+g_j]\subset(0,1/4)$ tending to zero,
with margins as in Lemma~\ref{lem:barrier}, and use nonzero
values $b_j$ in \eqref{eq:b-choice}. Write the partial fractions
of \eqref{eq:F-profile} as
\[
 F(t)=t^{2\mu}\sum_{\zeta}\frac{\lambda_\zeta}{t-\zeta},
 \qquad |\lambda_\zeta|\le C p e^{-p},
 \qquad p=p(\zeta).
\]
There are at most $2p^{3/2}$ roots at a given $p$.
The series also represents zero for $|t|<1/2$ and
$\operatorname{Re}t<0$, by the exterior identity in
\eqref{eq:barrier} and absolute convergence.

By increasing the starting scales we can arrange that the
closed discs with centres $\zeta$ and radii $p^{-2}/4$ are
pairwise disjoint and stay in
$|t-a_j|<R_j+g_j$, with $\operatorname{Re}\zeta>p^{-2}$.
Indeed, on one circle the separation before perturbation is at
least $cR_j p^{-3/2}$. The separation of successive radii on
either side of $R_j$ is $3d_n/8$ at stage $n$, whereas
$p_n^{-2}/d_n=2^{-5n}p_0^{-2}/g_j$. These bounds absorb both
the perturbation of the roots and the disc radii. Discs assigned to distinct intervals have disjoint projections
on the real axis. The bound $|\operatorname{Im}\zeta|\ge p^{-2}$
keeps the discs away from the real line.

Put $n_p=\lfloor\sqrt p\rfloor$. From the closed unit bidisc
in $y$ delete the cylinders $|y_1-\zeta|<p^{-2}/4$ with
$n_p\le n$ to obtain $V_n$. At each finite stage only finitely
many cylinders are deleted. Define
\[
 \begin{aligned}
 g(x,y)&=x_1^{2\mu}\sum_\zeta\lambda_\zeta
 \left(-\sum_{h=0}^{n_p-1}\frac{x_1^h}{\zeta^{h+1}}
            +\frac{(x_1/\zeta)^{n_p}}{y_1-\zeta}\right),\\
 f(x,y)&=(y_1-x_1,\,y_2-g(x,y)).
 \end{aligned}
\]
The exponent $n_p$ in the last term makes the set of poles
in each coefficient finite. A term with a pole at $\zeta$
first occurs at degree $2\mu+n_p$, by which stage the
corresponding cylinder has been removed. The constant parts
of each coefficient converge absolutely since
$|\zeta|^{-1}\le p^2$.

For completeness take a smooth radial cutoff $\chi$ on $\C$
equal to zero on $|w|\le 1/8$ and one on $|w|\ge1/4$.
Replace $(y_1-\zeta)^{-1}$ by
\[
        \frac{\chi(p^2(y_1-\zeta))}{y_1-\zeta}.
\]
Its real derivatives of order $l$ have supremum at most
$C_l p^{2(l+1)}$, and all jets agree with those of the
reciprocal on $V_\infty$. Summing absolute coefficient norms
on $|x|_\infty\le r$ gives the majorant
\[
 C_l\sum_{p\ge1} e^{-p} p^{2\sqrt p+2l+7}
                \max(1,r)^{2\mu+\sqrt p}<\infty .
\]
Indeed the logarithm of the factor multiplying $e^{-p}$ is
$O_l(\sqrt p\log p)$ for fixed $r$. This proves the required
convergence and furnishes an actual smooth extension $\widetilde g$,
holomorphic in $x$. We have $f_y(0,0)=\mathrm{Id}$.
As $g$ is independent of $y_2$, a smooth solution is
\[
               B(x)=(x_1,\widetilde g(x,(x_1,0))).
\]

We now determine values which are forced for \emph{every}
solution. If $t=x_1$ is real or $\operatorname{Re}t<0$, it
avoids every deleted disc. For such $t$ the identity
\[
 -\sum_{h=0}^{n_p-1}\frac{t^h}{\zeta^{h+1}}
       +\frac{(t/\zeta)^{n_p}}{t-\zeta}=\frac1{t-\zeta}
\]
gives $g(x,(t,0))=F(t)$. For $x$ sufficiently small,
$(x,(t,F(t)))$ lies in $X_\infty$ and is a zero of $f$.
Equality of the graph germs forces $B(x)=(t,F(t))$ there.
On $\operatorname{Re}x_1<0$ this gives $B(x)=(x_1,0)$.
By continuity of all real derivatives,
\[
 \operatorname{Tay}_0B=(x_1,0),\qquad
 \det\big(e_1,B(a_j,0)\big)=b_j\ne0 .
\]
Since $a_j\to0$, every neighbourhood contains a pair of image
vectors spanning $\C^2$.
\end{proof}

The discrepancy can already be seen in finite truncations. Let
$g_N$, for $N\ge1$, denote truncation in $x$ through degree $N$, and set
\[
 b_N(t)=g_N((t,0),(t,0)).
\]
The equations $y_1=x_1$, $y_2=g_N(x,y)$ have degree at most
$N$ in $x$, with holomorphic coefficients in $y$ near zero.
Their regular graph is $y=(x_1,b_N(x_1))$. On the negative
real axis the coefficient bound gives
\[
 b_N(t)=F(t)+O_N(|t|^{N+1})=O_N(|t|^{N+1}).
\]
Yet $b_N$ is rational and has residue $\zeta^{2\mu}\lambda_\zeta$
at each pole with $2\mu+n_p\le N$ and $\lambda_\zeta\ne0$.
For all sufficiently large $N$ it is therefore nonzero.
The target span of the $N$-jet is a line while the graph
projects onto a germ spanning the plane. A bound on the degree
in $x$ before solving the implicit equation does not bound the
order at which its solution leaves that line. The example concerns an implicit graph on decreasing domains.
We make no identification of this graph with a normal form at
an elliptic critical point.

\section{Realization by an analytic Hamiltonian}\label{sec:realization}

We seek a Hamiltonian for which the last angle has mean velocity
$\omega_{12}+F(s)$. The function $F$ in \eqref{eq:F-profile} may
be flat and nonzero arbitrarily close to zero. We shall obtain the
term $zF(s)$ by averaging two opposite Fourier modes of an analytic
Hamiltonian. There are two requirements on this calculation.
The part of the average which is polynomial in the actions must
cancel exactly, and the remaining oscillations must allow us to
compute the mean on an arbitrary invariant torus.

\subsection{Amplitudes and an exact transformation}

\emph{Choosing the amplitudes.}
Fix one of the quadratics in \eqref{eq:placed} and write
\[
 L_i(s)=p(s-\zeta_i)(s-\bar\zeta_i),\qquad
 p=p_i,\qquad \operatorname{Im}\zeta_i>0 .
\]
The averaging below will produce a term
$-s^{2\mu}u_i\bar u_i/L_i$, where the bar on a polynomial conjugates
its coefficients and leaves $s,z$ fixed. We look for $u_i$ such that
the remainder of $u_i\bar u_i$ upon division by $L_i$ in the variable
$s$ equals $-z(A_i+C_i s)$. Since the constant and quadratic terms
in $z$ should be divisible by $L_i$, take
\[
 u_i(s,z)=a_i(s-\zeta_i)+z b_i(s-\bar\zeta_i),\qquad a_i>0 .
\]
Then
\begin{align*}
 u_i\bar u_i
 &= (|a_i|^2+z^2|b_i|^2)(s-\zeta_i)(s-\bar\zeta_i)\\
 &\quad+z\big(a_i b_i(s-\bar\zeta_i)^2
                 +a_i\bar b_i(s-\zeta_i)^2\big).
\end{align*}
Evaluation at $\zeta_i$ determines the product $a_i b_i$.
Evaluation at $\bar\zeta_i$ gives the conjugate equation. Put
\[
 t_i=-\frac{A_i+C_i\zeta_i}{(\zeta_i-\bar\zeta_i)^2},\qquad
 a_i=\sqrt{|t_i|},\qquad b_i=t_i/a_i .
\]
Here and below we omit the indices with $t_i=0$, for which both
$A_i$ and $C_i$ vanish by reality. This splitting gives
$|b_i|=a_i$, so the two coefficients have the same exponential
decay. Since the quotient in $s$ is constant in that variable,
comparison of the leading coefficients gives
\[
 J_i(z)=\frac{|a_i|^2+2z\operatorname{Re}t_i+z^2|b_i|^2}{p},
 \qquad
 \frac{u_i\bar u_i}{L_i}=J_i(z)-z\frac{A_i+C_i s}{L_i}.
\]
Thus adding $s^{2\mu}J_i(z)$ to the original Hamiltonian will
leave exactly the requisite contribution to $zF(s)$.

\emph{The analytic series.}
Let $X=(\theta_1,\ldots,\theta_{10})$, and let $V$ be real analytic
near the zero section, depending only on $\theta_1,\ldots,\theta_9,s$,
of zero angular mean at each $s$, and of order $O(s^\mu)$. Define
\begin{align}
 U_i&=\sqrt{1+I_{10}}\,e^{2\pi i k_i\cdot\theta},\qquad
 B=s^\mu\sum_i(u_i U_i+\bar u_i\bar U_i),\notag\\
 H&=H_0+s^{2\mu}\sum_i J_i(z)+B+V .\label{eq:real-H}
\end{align}
The branch of the square root takes the value one at $I_{10}=0$.
We use $\bar U_i=\sqrt{1+I_{10}}\,e^{-2\pi i k_i\cdot\theta}$,
the holomorphic extension of the complex conjugate on the real
domain. The choice of the tenth action will make the bracket
of $U_i$ with $\bar U_j$ independent of the actions.

To see that the analytic domain is uniform over all choices of
intervals, let $K$ bound $|k_i|_1/p_i$ in \eqref{eq:placed}. Fix
$0<R_0<1/2$ and $h>0$ with $2\pi Kh<1/8$ and $h<1/(4\pi)$.
On the domain
\[
 \mathcal U=\{|\operatorname{Im}\theta|_\infty<h,\ |I|<R_0\}
\]
we have $|U_i|+|\bar U_i|\le C e^{p/8}$. By
Lemma~\ref{lem:barrier}, $|\zeta_i|\le 2$ for large initial
scales and $|\zeta_i-\bar\zeta_i|\ge2p^{-2}$. Hence
\begin{align*}
 |t_i|&\le C p^4 e^{-p},\\
 |u_i|+|\bar u_i|&\le C p^2 e^{-p/2},\qquad
 |J_i|\le C p^3 e^{-p}.
\end{align*}
Since there are at most $Cp^{3/2}$ indices at each $p$, the sums
converge normally. If all initial scales exceed $p_*$, then
\[
 \|B\|_{\mathcal U}+
 \bigg\|s^{2\mu}\sum_i J_i\bigg\|_{\mathcal U}
 \le C\sum_{p\ge p_*}p^6 e^{-p/4}.
\]
The potential \eqref{eq:gap-potential} will be analytic on this
same domain. For a general $V$ we work on a smaller common domain
as needed. In particular $H-H_0=O(s^\mu)$, and no division by
$L_i(s)$ occurs in \eqref{eq:real-H}.

\emph{The first change of variables.}
We use the convention
$\{A,G\}=A_\theta\cdot G_I-A_I\cdot G_\theta$, so that
$\frac{d}{dt}A\circ\Phi_G^t=\{A,G\}\circ\Phi_G^t$ for the
Hamiltonian flow of $G$. Put
\[
 G=\frac{s^\mu}{2\pi i}\sum_i
       \frac{u_i U_i-\bar u_i\bar U_i}{L_i(s)},\qquad
 \Phi=\Phi_G^1 .
\]
This generator is real on the real domain. For real $s$, the
estimate $|\partial_s^j(1/L_i)|\le (j+1)!\,p^{2j+3}$
proved after \eqref{eq:F-profile} applies.
Every fixed number of derivatives in the angles costs only a
power of $p$. It follows that $G=s^\mu G_*$, where $G_*$ and
all its real parameter derivatives are bounded on a smaller
angle strip and are holomorphic there in $\theta$ and $I_{10}$.

The flow fixes $s,z$, since $G$ is independent of
$\theta_{11},\theta_{12}$. With these real parameters fixed, even
the last two angle velocities $G_s,G_z$ are holomorphic in the
remaining variables. On two nested complex domains in those
variables we have the bounds
\[
 |\dot I|\le C|s|^\mu,\qquad |\dot\theta|\le C|s|^{\mu-1}.
\]
For $|s|$ small the resulting displacements over $|t|\le1$
are less than the distance from the smaller domain to the
boundary of the larger one. Existence and analytic dependence
for the restricted flow therefore apply for both signs of time.
On the real domain the flow is smooth in all variables. It is
exact symplectic, since for $\lambda_0=I\cdot d\theta$ one has
\[
 \frac{d}{dt}(\Phi_G^t)^*\lambda_0
 =(\Phi_G^t)^*d(I\cdot G_I-G).
\]
In particular $\Phi$ and its inverse are defined near
$\mathcal T_0$ with the displacement bounds just obtained.

\emph{Termination of the bracket calculation.}
The relation $k_{i,11}=k_{i,12}=0$ implies
$k_i\cdot\nabla H_0=k_i\cdot w(s)=L_i(s)$. Thus
\[
 \{H_0,U_i\}=-2\pi i L_i U_i,\qquad
 \{H_0,\bar U_i\}=2\pi i L_i\bar U_i,\qquad
 \{H_0,G\}=-B .
\]
In a bracket between two oscillator modes the only contributing
coordinate pair is $(\theta_{10},I_{10})$. Put $R=\sqrt{1+I_{10}}$.
Since every $k_{i,10}=1$, we obtain
\begin{align*}
 \{U_i,U_j\}
 &=2\pi i(RR'-R'R)e^{2\pi i(k_i+k_j)\cdot\theta}=0,\\
 \{U_i,\bar U_j\}
 &=2\pi i(RR'+R'R)e^{2\pi i(k_i-k_j)\cdot\theta}\\
 &=2\pi i e^{2\pi i(k_i-k_j)\cdot\theta}.
\end{align*}
The coefficients in $s,z$ commute with every such mode.
Consequently, interchanging $i,j$ in the second mixed term,
\[
 \{B,G\}
 =-s^{2\mu}\sum_{i,j} u_i\bar u_j
       \left(\frac1{L_i}+\frac1{L_j}\right)
         e^{2\pi i(k_i-k_j)\cdot\theta}.
\]
This bracket depends only on $\theta_1,\ldots,\theta_9,s,z$.
Any function of these variables commutes with $G$, since $G$
uses no action in the first nine pairs and no angle in the last
two. In particular, writing $P=\{B,G\}$, we have
\[
 P\circ\Phi_G^t=P,\qquad
 B\circ\Phi_G^t=B+tP,\qquad
 H_0\circ\Phi_G^t=H_0-tB-\tfrac12 t^2P .
\]
The terms $V$ and $J_i$ are unchanged. At $t=1$ the diagonal of
$P/2$ is $-s^{2\mu}\sum_i u_i\bar u_i/L_i$, whose polynomial
part cancels the added sum in \eqref{eq:real-H}. We have proved
\begin{align}
 H\circ\Phi
 &=H_0+s^{2\mu}\sum_i J_i(z)+V+\tfrac12\{B,G\}\notag\\
 &=H_0+zF(s)+C(X,s,z),\qquad C=V+C_{\rm osc},\label{eq:exact-triangular}\\
 C_{\rm osc}
 &=-\frac{s^{2\mu}}2\sum_{i\ne j}
 u_i\bar u_j\left(\frac1{L_i}+\frac1{L_j}\right)
                  e^{2\pi i(k_i-k_j)\cdot\theta}.\notag
\end{align}
For each fixed derivative the summands on a smaller strip have
a majorant $C(p_ip_j)^A e^{-(p_i+p_j)/4}$ for a fixed $A$.
Absolute convergence permits grouping equal differences.
By Lemma~\ref{lem:place} no off-diagonal difference is zero,
and its ninth entry $p_i-p_j$ is even. Thus $C$ has mean zero
and only $V$ can contribute a mode with odd ninth entry.
All these statements hold for every sufficiently small real $s$.

\subsection{The second transformation and the formal normal form}

The nonconstant part of \eqref{eq:exact-triangular} involves only
the first nine angles. For $m\in\Z^9$ put $\widetilde m=(m,0,0,0)$,
$D_m(s)=\widetilde m\cdot w(s)$ and write
\[
 C(X,s,z)=\sum_{m\ne0}C_m(s,z)e^{2\pi i\widetilde m\cdot\theta}.
\]
We shall need the equality of first derivatives of the transformed
Hamiltonians even at a boundary point of the parameter set on
which we solve the homological equation. We accordingly construct
a smooth change on an open neighbourhood. Fix $0<\kappa_b<\gamma/4$
and
\[
 \sigma_b>\max\{6\tau+60,\ \tau+18+2(\mu-1)(\tau+1)\}.
\]
Set
\[
 E=\{s:|D_m(s)|\ge\kappa_b |m|_1^{-\sigma_b}
                        \text{ for all }0\ne m\in\Z^9\}.
\]
We claim that a smooth exact symplectic map $\Psi$ preserving $s,z$
satisfies
\begin{equation}\label{eq:normal-good}
 H\circ\Phi\circ\Psi=H_0+zF(s)
\end{equation}
with equality of all derivatives at every small $s\in E$.

Take a smooth even function $\chi$ equal to zero on $[-1/2,1/2]$
and one for $|t|\ge1$. For $m\ne0$ put $q=|m|_1$,
$\chi_m(s)=\chi(q^{\sigma_b}D_m(s)/\kappa_b)$ and define
\[
 S_2=\sum_{m\ne0}
 \frac{\chi_m(s)}{2\pi iD_m(s)}
 C_m(s,z)e^{2\pi i\widetilde m\cdot\theta},
\]
where the quotient is extended by zero near a zero of $D_m$.
The function $g(t)=\chi(t)/t$, extended at zero, has bounded
derivatives of all orders. The identity
\[
 \frac{\chi_m(s)}{D_m(s)}
 =\frac{q^{\sigma_b}}{\kappa_b}
   g\left(\frac{q^{\sigma_b}D_m(s)}{\kappa_b}\right)
\]
and $|D_m'|+|D_m''|\le Cq$ bound the $j$th derivative of the
quotient by $C_j q^{\sigma_b+j(\sigma_b+1)}$. On the other hand,
$C/s^\mu$ extends smoothly through $s=0$, with all parameter
derivatives bounded on a smaller strip. Moving the Fourier
integration contour in each angle gives, for some $b>0$,
\[
 |\partial_s^j\partial_z^a(C_m/s^\mu)|\le C_{j,a}e^{-bq}.
\]
It follows that $S_2/s^\mu$ has the same smoothness and is analytic
on a further smaller angle strip. The opposite modes in $S_2$
are conjugate by evenness of $\chi$.

The flow of $S_2$ fixes $X,s,z$. Its time-one map $\Psi$ makes
the translations
\[
 I_{1:10}\longmapsto I_{1:10}-\partial_X S_2,\qquad
 (\theta_{11},\theta_{12})\longmapsto
 (\theta_{11},\theta_{12})+\partial_{(s,z)} S_2 ,
\]
where $I_{1:10}$ denotes the first ten entries of $I$.
These translations are respectively $O(|s|^\mu)$ and
$O(|s|^{\mu-1})$. Since $H_0$ is affine in the translated actions,
\[
 H\circ\Phi\circ\Psi-H_0-zF(s)
 =\sum_{m\ne0}(1-\chi_m(s)) C_m(s,z)
                   e^{2\pi i\widetilde m\cdot\theta}.
\]
At $s\in E$, each factor $1-\chi_m$ vanishes with all its derivatives,
including when the argument of $\chi$ is $1$ or $-1$. Convergence
of the differentiated series proves \eqref{eq:normal-good}.

\emph{Determination of the formal normal form.}
By \eqref{eq:alg}, $0\in E$. By \eqref{eq:F-profile} and the
grouping argument of Section~\ref{sec:poles}, every derivative
of $F$ at zero vanishes. Thus the Taylor series in $I$ of
$Y=\Phi\circ\Psi$ conjugates $H$ formally to $H_0$. Its angular
and action components are $\theta+O(|I|^2)$ and $I+O(|I|^3)$,
respectively, since $\mu\ge3$. The coefficients are analytic in
the angles by the strip estimates for the generators and the
variational equations of their flows.

For clarity, suppose two formal series $N_1,N_2$ in the actions
alone, with common linear part $\omega\cdot I$, satisfy
$N_2=N_1\circ T$ under a formal canonical change with the identity
marking and fixing the zero section pointwise. Comparing the linear
terms in $N_2=N_1\circ T$ and using the nonresonance of $\omega$ shows
that the linear action part of $T$ is the identity. Suppose inductively
that, for $j\ge2$,
\[
 T(\theta,I)=
 (\theta+a_{j-1}+O(|I|^j),\,I+b_j+O(|I|^{j+1})),
\]
where the subscripts denote homogeneous degrees in $I$.
Counting $dI$ with weight one and $d\theta$ with weight zero,
the degree $j$ term of $T^*d\lambda_0-d\lambda_0=0$ gives
\[
 d(b_j\cdot d\theta-a_{j-1}\cdot dI)=0 .
\]
Contraction with the Euler field $I\cdot\partial_I$ and homogeneity
show that this closed form equals $-dP_j$ for
$P_j=I\cdot a_{j-1}/j$. Thus the degree $j$ part of $N_2-N_1$ is
\[
 \omega\cdot b_j=-\omega\cdot\partial_\theta P_j .
\]
Its mean is zero and it depends only on $I$, so it vanishes.
Nonresonance implies $P_j$ depends only on $I$. Composing $T$
on the left with the inverse time-one map of $P_j$ preserves
$N_1$ and removes the indicated homogeneous terms. Induction
proves uniqueness and hence $N_H=H_0$. Finally
\[
 \nabla H_0=w(s)+(v\cdot I+2sI_9)e_{11}.
\]
The value at zero and the derivatives
$\partial_s,\partial_{I_5},\partial_s^2$ there yield
$\omega,v,e_{11},2e_9$. These are independent and span every
coefficient, so $\ell(H)=4$.

\subsection{A lower bound using whole tori}

First we estimate the measure lost outside $E$. If a mode $m$
with $q=|m|_1$ fails its inequality at some $|s|\le r$, then
\[
 \gamma q^{-\tau}\le|D_m(0)|
 \le Cqr+\kappa_b q^{-\sigma_b}.
\]
Since $\sigma_b>\tau$ and $\kappa_b<\gamma/4$, this requires
$q\ge c r^{-1/(\tau+1)}$.

On any interval $J$ of length $a>0$, a polynomial $P$ of degree
at most two, not identically zero, satisfies
\[
 \frac{\Leb_1\{s\in J:|P(s)|<t\}}{a}
 \le C\left(\frac{t}{\|P\|_{L^\infty(J)}}\right)^{1/2}.
\]
Indeed, let $u>0$ be the length of this sublevel set. Removing
an interval of radius $u/6$ about each point selected leaves length
at least $u/3$ after two choices. We therefore have $x_1,x_2,x_3$
in the set with $|x_i-x_j|\ge u/6$ for $i\ne j$. For $s\in J$,
\[
 P(s)=\sum_{i=1}^3 P(x_i)\prod_{j\ne i}\frac{s-x_j}{x_i-x_j},
 \qquad |P(s)|\le 3t(6a/u)^2 .
\]
Using $J=[-r,r]$ and $\|D_m\|_{L^\infty(J)}\ge|D_m(0)|$ bounds
the relative loss for a single mode by $Cq^{(\tau-\sigma_b)/2}$.
There are at most $C q^8$ vectors of length $q$ in $\Z^9$.
Consequently
\[
 \frac{\Leb_1([-r,r]\setminus E)}{2r}
 \le C\sum_{q\ge c r^{-1/(\tau+1)}} q^{8+(\tau-\sigma_b)/2}.
\]
Comparison with the integral of this power gives
\begin{equation}\label{eq:good-s}
 \Leb_1([-r,r]\setminus E)\le C r^{1+\delta},\qquad
 \delta=\frac{(\sigma_b-\tau)/2-9}{\tau+1}>\mu-1 .
\end{equation}

\emph{The arithmetic of the remaining actions.}
Write $\mathcal D_n$ for the union of all Diophantine classes
in dimension $n$. This is a Borel set, since it suffices to take
integer exponents and reciprocals of positive integers as constants.
With $w_{1:10}$ denoting the first ten entries define
\begin{equation}\label{eq:rho-s}
 \rho(s)=(w_{1:10}(s),\omega_{12}+F(s)),\qquad
 \mathcal A=\{s:\rho(s)\in\mathcal D_{11}\}.
\end{equation}
For $s\in E$, equality of first derivatives in \eqref{eq:normal-good}
gives the actual translation frequency on
$Y(\T^{12}\times\{I\})$,
\begin{equation}\label{eq:nu-barrier}
 \nu(I)=w(s)+
  (v\cdot I+2s I_9+z F'(s)) e_{11}+ F(s)e_{12}.
\end{equation}
For modes with $k_{11}=0$ the divisors of $\nu(I)$ are precisely
those of $\rho(s)$. Suppose $s\in E\cap\mathcal A$ and fix every
other action except $I_5$. Since $v_5=1$, the remaining modes
satisfy
\[
 \partial_{I_5}(k\cdot\nu)=k_{11}\ne0.
\]
On this line the sum of the lengths at thresholds
$|k|_1^{-\sigma'}$, with $\sigma'>12$, is bounded by
\[
 \sum_{k_{11}\ne0}\frac{2|k|_1^{-\sigma'}}{|k_{11}|}
        \le C\sum_{q\ge1}q^{11-\sigma'}<\infty.
\]
Almost every $I_5$ therefore violates only finitely many inequalities
by the first lemma of Borel and Cantelli. Excluding the countably many
exact zeros as well, one can decrease the constant to cover the
finite exceptions. Taking the larger of the resulting exponent
and the exponent for $\rho(s)$ gives $\nu(I)\in\mathcal D_{12}$.
Fubini's theorem applies to this Borel condition without any
uniform choice of Diophantine constants over $\mathcal A$.

\emph{Passage to phase volume.}
Choose $C_0$ so that the action displacement of $Y$ on
$\mathcal B_r$ is at most $C_0 r^\mu$ for all small $r$. Set
\[
 \mathcal L_r=
 \{I\in B_{r-C_0r^\mu}:s\in E\cap\mathcal A,\
                            \nu(I)\in\mathcal D_{12}\}.
\]
The set $Y(\T^{12}\times\mathcal L_r)$ is a Borel union of whole
KAM tori in $\mathcal B_r$. Indeed $Y$ is a diffeomorphism between
open sets, its restrictions to the parallel tori are analytic
embeddings, and symplecticity preserves the Lagrangian condition.
The choice of the inner radius controls every angle of each torus.
The volume of the union equals $\Leb_{12}(\mathcal L_r)$ by
symplecticity and our normalization of Haar measure. Two errors
remain after the null sets just discarded. The shell costs at most
\[
 C\big(r^{12}-(r-C_0r^\mu)^{12}\big)\le C' r^{11+\mu},
\]
and \eqref{eq:good-s} bounds the cost of removing $s\notin E$
by $C r^{11}r^{1+\delta}$ since the section volume is at most
$\Leb_{11}(B_r^{11})$. Division by $\Leb_{12}(B_r)$ gives
\begin{equation}\label{eq:barrier-lower}
 m_H(r)\ \ge\
 \frac{\Leb_{12}\{I\in B_r:s\in\mathcal A\}}{\Leb_{12}(B_r)}
              -O(r^{\mu-1}+r^\delta).
\end{equation}

\subsection{An obstruction independent of the marking}

A necessary condition on $s$ must hold even outside $E$.
We use only $\Phi$, for which \eqref{eq:exact-triangular} holds
throughout a neighbourhood. Choose $\mathcal B_\epsilon$ small
enough that $\Phi^{-1}$ is defined there and $|I_9|<1$ on its
image. Consider an arbitrary $C^1$ embedded $12$-torus contained in
$\mathcal B_\epsilon$ whose flow is $C^1$ conjugate to a translation
of rationally independent frequency $\lambda$. After applying
$\Phi^{-1}$ write its parametrization as
\[
 \varphi\longmapsto(\theta(\varphi),I(\varphi)),\qquad
 \varphi\in\T^{12},\qquad \dot\varphi=\lambda .
\]
Throughout this argument we use the coordinates of
\eqref{eq:exact-triangular}. The last two actions $s,z$ are
first integrals, hence constant on the torus by minimality.
Writing $\partial_\lambda=\lambda\cdot\partial_\varphi$, Hamilton's
equations along the embedding become
\begin{align*}
& \partial_\lambda X = w_{1:10}(s),\\
& \partial_\lambda I_{1:10} = -\partial_X C(X,s,z),\\
 &\partial_\lambda\theta_{11}
  =\omega_{11}+v\cdot I+2sI_9+zF'(s)+\partial_s C(X,s,z),\\
& \partial_\lambda\theta_{12}
  =\omega_{12}+F(s)+\partial_z C(X,s,z).
\end{align*}

\emph{The angular projection.}
Lift the angles to the universal cover of the parameter torus.
By periodicity, translation of the argument by an integer vector
changes the lift by a constant integer vector. These increments
give integer matrices $M$ and $N$ with ten and two rows,
respectively. Thus $X=M\varphi+x(\varphi)$ on the cover, with
$x$ periodic. The equation
$\partial_\lambda x=w_{1:10}(s)-M\lambda$ has a constant right
side whose mean must be zero. Minimality then makes $x$ constant.
Modulo the respective integer lattices we have
\begin{equation}\label{eq:angle-winding}
 \begin{aligned}
& X=M\varphi+x_0,\quad M\lambda=w_{1:10}(s),\\
& (\theta_{11},\theta_{12})=N\varphi+y(\varphi),
 \end{aligned}
\end{equation}
where $y$ is periodic. At this point no rank property of $M$
has been assumed.

Let $h\in\R^{12}$ satisfy $Mh\in\Z^{10}$ and denote the
difference $g(\varphi+h)-g(\varphi)$ by $\Delta_h g(\varphi)$. The two
arguments $\varphi+h,\varphi$ give the same $X$ modulo $\Z^{10}$.
The action equations give
\[
 \partial_\lambda\Delta_h I=0,\qquad
 \int_{\T^{12}}\Delta_h I\,d\varphi=0 .
\]
Thus $\Delta_h I=0$ by minimality. The right sides of both last
angle equations now have the same value at these two arguments.
Subtracting the equations for their lifts gives
$\partial_\lambda\Delta_h y=0$, whence $\Delta_h y=0$ by the
same zero mean argument.

With $D=\binom{M}{N}$, injectivity of the embedding now gives
\[
 Dh\in\Z^{12}\ \Longrightarrow\
 \Delta_h I=0,\quad \Delta_h\theta=0\bmod\Z^{12}
 \ \Longrightarrow\ h\in\Z^{12}.
\]
For $h\in\ker_{\R}D$ this applies to $th$ for every $t\in\R$,
so $h=0$. Applying the implication to the inverse images of
the coordinate vectors gives
\[
 D^{-1}\Z^{12}\subset\Z^{12},\qquad
 \det D,\ \det D^{-1}\in\Z,\qquad |\det D|=1 .
\]
In fact the angular projection in these coordinates
is a diffeomorphism. Equality of the angles implies $Mh\in\Z^{10}$
and hence $\Delta_h y=0$, so also $Nh\in\Z^2$. This proves injectivity.
For $h\in\ker_{\R} M$ we have $\Delta_{th}y=0$ for every $t$,
which gives $D_\varphi y\,h=0$. A vector in the kernel of the
angular differential would therefore belong to $\ker_{\R}D$.
The projection is a local diffeomorphism and is onto by compactness
and connectedness.

\emph{Averaging and transfer of the arithmetic condition.}
In particular $M$ has rank ten. For $0\ne a\in\Z^{10}$,
\[
 \int_{\T^{12}}e^{2\pi i a\cdot X}\,d\varphi
 =e^{2\pi i a\cdot x_0}\!
 \int_{\T^{12}}e^{2\pi i(M^Ta)\cdot\varphi}\,d\varphi=0,
\]
since $M^T$ is injective. Thus $X$ sends Haar measure to Haar
measure. The mean of $\partial_z C$ is the $z$ derivative of
the zero mean of $C$. Averaging the last angle equation and
using the first entry of $w$ gives
\begin{equation}\label{eq:last-average}
 N_2\lambda=\omega_{12}+F(s),\qquad M_1\lambda=\omega_1 .
\end{equation}
Here $N_2$ and $M_1$ denote the second and first rows of $N$ and
$M$, respectively. Whenever $F(s)=b$ as in \eqref{eq:b-choice},
\[
 (P M_1+Q N_2)\lambda
   =P\omega_1+Q(\omega_{12}+b)=0.
\]
The row is nonzero by independence of the rows of $D$ and $Q>0$.
This contradicts rational independence.

More generally write $T=\binom{M}{N_2}$. Then $\rho(s)=T\lambda$
and $T^T$ is injective. If $\lambda\in\DC(\alpha,\sigma)$, then
for $0\ne a\in\Z^{11}$ we have
\[
 |a\cdot\rho(s)|\ge\alpha|T^Ta|_1^{-\sigma}
     \ge\alpha\|T^T\|_{1\to1}^{-\sigma}|a|_1^{-\sigma}.
\]
Thus $s\in\mathcal A$ for every KAM torus in this neighbourhood.
This conclusion is independent of a bound on the marking and
holds in the original coordinates because $\Phi$ preserves $s$.

Combining the necessary condition on $s$ with the volume of the
constructed tori reduces the density calculation to one variable.

\begin{proposition}
\label{prop:exact-profile}
For \eqref{eq:real-H}, define
$D_{\mathcal A}$ by \eqref{eq:section-avg} using the restriction of
$\mathcal A$ from \eqref{eq:rho-s} to $(-1/4,1/4)$. Then for
all sufficiently small $r$,
\[
 0\le D_{\mathcal A}(r)-m_H(r)
         \le C(r^{\mu-1}+r^\delta).
\]
In particular $m_H(r)\to1$ if and only if $\mathcal A$
has one-dimensional density one at zero.
\end{proposition}
\begin{proof}
Every admissible union in $\mathcal B_r$ is contained in the
set $I_{11}\in\mathcal A$ by the preceding argument. Taking the
supremum gives $m_H(r)\le D_{\mathcal A}(r)$, and the reverse
estimate with error is \eqref{eq:barrier-lower}. For the last
assertion, let $u(r)=\Leb_1([-r,r]\setminus\mathcal A)/(2r)$.
The section weight in \eqref{eq:section-avg} is bounded above
by $r^{11}$ on $[-r,r]$ and below by $(3/4)^{11/2}r^{11}$ on
$[-r/2,r/2]$. Consequently
\[
 c\,u(r/2)\le 1-D_{\mathcal A}(r)\le C\,u(r).
\]
Both errors in the volume estimate tend to zero, which proves
the equivalence.
\end{proof}

\subsection{Frequency jets and the realized frequency map}

An arithmetic density estimate in the affine space through
$\omega$ generated by the positive order derivatives requires
the image of the frequency map to lie in that space. This
containment is part of the nondegeneracy hypothesis in
\cite[Definition 2.2 and Theorem 1.2]{G16}. For a map with
this nondegeneracy and a Diophantine value at the origin,
Garay obtains density one of the inverse image of a suitably
enlarged Diophantine class. For an analytic map, any linear
equation satisfied by every Taylor coefficient holds throughout
the germ.

The constructed tori have frequencies \eqref{eq:nu-barrier}
on the retained parameters. The same formula defines a smooth
map on the full parameter ball.
We do not need an identification with any particular extension
of $\Omega$ away from its good parameters.
The function $F$ satisfies $F^{(i)}(0)=0$ for every $i\ge0$.
Yet on a sequence of intervals tending to zero it satisfies
\[
        F(s)=b,\qquad P+Q(\omega_{12}+b)=0,\qquad b\ne0 ,
\]
where $P,Q$ are integers depending on the interval and $Q>0$.
The affine span of the jets of $\nu$ is
$\omega+\Span\{v,e_9,e_{11}\}$. Even the larger linear span $V_H$
does not contain $e_{12}$, since the first component of $\omega$
is one and the first components of the other three generators
are zero. The twelfth component is constant on the affine span,
whereas on a prescribed interval it changes by $b$.
Although $|b|$ is smaller than every fixed power of $|s|$ as the
intervals approach zero, the whole interval becomes resonant. Proposition~\ref{prop:implicit}
exhibits the same discrepancy between derivatives and values
for an implicit graph. The dynamical exclusion argument is
independent of that proposition.

\section{Exclusion, instability and the range of densities}\label{sec:mass}

\subsection{A Fourier mode at each endpoint}
A small loss at every endpoint would suffice to construct an example
with $m_H(r)\to0$. To prove Theorem~\ref{thm:exclusion} we must
exclude even a single irrational torus at every nonzero $s$ in a
fixed interval about zero. We therefore choose the endpoints
\emph{before} the intervals of Lemma~\ref{lem:barrier}. Each endpoint
will be a real zero of a divisor. A Fourier mode with this divisor
will force a large oscillation of $I_9$ in a whole interval around
the zero, however small the amplitude of the mode.

For $j\ge j_0$ let $n=8^j$ and take the two vectors in $\Z^{12}$
\begin{align*}
 m_{j,+}&=(-\lfloor n\xi+\omega_9\rfloor-2)e_1+n e_5+e_9,\\
 m_{j,-}&=(-\lfloor n\xi+\omega_9\rfloor+1)e_1+n e_5+e_9 .
\end{align*}
Write $L_m(s)=m\cdot w(s)$. Since $\omega_1=v_5=1$ and
$\omega_5=\xi$, putting $t_n=n\xi+\omega_9-\lfloor n\xi+\omega_9\rfloor$
gives
\[
 L_{m_{j,+}}(s)=t_n-2+ns+s^2,\qquad
 L_{m_{j,-}}(s)=t_n+1+ns+s^2 .
\]
Both polynomials are strictly increasing on $[-3/n,3/n]$ for
large $j_0$. The first changes sign between $1/(2n)$ and $3/n$,
the second between $-3/n$ and $-1/(2n)$. Denote the resulting
zeros by $s_{j,+}$ and $s_{j,-}$, respectively. For either sign,
\[
 \frac1{2n}\le |s_{j,\pm}|\le\frac3n,\qquad
 |s_{j+1,\pm}|\le \frac{3}{8n}\le\frac34|s_{j,\pm}|.
\]
Thus the positive and negative sequences approach zero strictly
monotonically from opposite sides.

In \eqref{eq:real-H} choose
\begin{equation}\label{eq:gap-potential}
 V=s^\mu\sum_{j\ge j_0,\ \pm}
 e^{-|m_{j,\pm}|_1}\,2\cos(2\pi m_{j,\pm}\cdot\theta).
\end{equation}
Here $n\le |m_{j,\pm}|_1\le Cn$. On a strip of width less than
$1/(4\pi)$ and for $|s|<1/2$ we have
\[
 \|V\|_\infty\le 4\sum_{j\ge j_0}\exp(-8^j/2).
\]
The potential has zero mean and commutes with $G$, since neither
depends on the last two angles, $G$ is independent of the first
nine actions and $V$ depends on neither $\theta_{10}$ nor $I_{10}$.
The two modes of
each cosine have ninth indices $1$ and $-1$. Neither can occur in
$C_{\rm osc}$ of \eqref{eq:exact-triangular}.

Around each zero take the closed interval
\[
 U_{j,\pm}=[s_{j,\pm}-d_{j,\pm},s_{j,\pm}+d_{j,\pm}],\qquad
 d_{j,\pm}=\frac{2^{-\mu-6}}{n}|s_{j,\pm}|^\mu e^{-|m_{j,\pm}|_1}.
\]
For all $j\ge j_0$ we can arrange $d_{j,\pm}\le |s_{j,\pm}|/16$.
The separation estimate above shows that these intervals are
pairwise disjoint. Throughout $U_{j,\pm}$ we have
\[
 |s|\ge\tfrac12 |s_{j,\pm}|,\qquad
 |L_{m_{j,\pm}}(s)|\le 2n d_{j,\pm},
\]
where the second bound follows by integrating $n+2s$ from the
zero. The proportionality of $d_{j,\pm}$ to the Fourier amplitude
will be used in the next argument.

\subsection{The core intervals and their endpoints}

\begin{proof}[Proof of Theorem~\ref{thm:exclusion}]
Fix $\mu\ge3$ and choose $j_0$ as above, with $|s_{j_0,\pm}|<1/4$.
For each sign and each adjacent pair $s_{j,\pm},s_{j+1,\pm}$ let
\[
 a=\tfrac12(s_{j,\pm}+s_{j+1,\pm}),\qquad
 R=\tfrac12|s_{j,\pm}-s_{j+1,\pm}|.
\]
Then $|a|-R=|s_{j+1,\pm}|>0$ and $|a|+R=|s_{j,\pm}|$.
Choose $g>0$ satisfying Lemma~\ref{lem:barrier} and
$10g<\min(d_{j,\pm},d_{j+1,\pm})$. The widths $g$ can be chosen
independently for different pairs. For the resulting countable family use Lemma~\ref{lem:place}
to realize \eqref{eq:placed} and take the starting scales large
enough for Lemma~\ref{lem:barrier}. On each interval choose
$P,Q$ as in \eqref{eq:b-choice}, with $|b|$ sufficiently small
for its starting scale. This determines the series in
\eqref{eq:F-profile} and hence the Hamiltonian in \eqref{eq:real-H}.

Choose $\epsilon<\min(|s_{j_0,+}|,|s_{j_0,-}|)$ so that
$\Phi^{-1}$ is defined on $\mathcal B_\epsilon$ and $|I_9|<1$
on the inverse image. Suppose a torus as in the theorem is
contained in $\mathcal B_\epsilon$. In the coordinates obtained by
pulling it back by $\Phi^{-1}$, the constants $s,z$ are unchanged,
and \eqref{eq:angle-winding} and \eqref{eq:last-average} hold.

\emph{Between the endpoint intervals.}
Let $U=\bigcup_{j,\pm}U_{j,\pm}$. If $0<|s|<\epsilon$ and $s\notin U$,
there is exactly one consecutive pair with $s$ between its endpoints.
For this pair the distance to each endpoint exceeds $10g$, so
$|s-a|<R-g$. For any other pair, the part added to its interval
by enlarging the radius from $R$ to $R+g$ lies in $U$. Thus $s$
is exterior to every other enlarged interval. The same conclusions
hold on an open interval about $s$, since the only accumulation
point of the endpoints is zero. In particular
\[
 F(s)=b,\qquad F'(s)=0,\qquad P\omega_1+Q(\omega_{12}+F(s))=0
\]
with $P,Q$ for the unique pair. The averaged equations give
$(P M_1+Q N_2)\lambda=0$. The winding matrix with rows $M,N$
is nonsingular and $Q>0$, so this is a nontrivial integer
relation on $\lambda$.

\emph{On an endpoint interval.}
The enlarged intervals of two adjacent pairs may overlap, and a
core of one pair may meet the transition region of the other.
We use the parity of the ninth Fourier index throughout $U$,
independently of $F(s)$. For $s\in U_{j,\pm}$ take $m=m_{j,\pm}$ and write $m'$
for its first ten entries. The equation for the ninth action on
the pulled back torus is
\[
 \lambda\cdot\partial_\varphi I_9(\varphi)
      =-\partial_{\theta_9} C(M\varphi+x_0,s,z).
\]
For $a'\in\Z^{10}$ the substitution $X=M\varphi+x_0$ gives
\[
 e^{2\pi i a'\cdot X}
 =e^{2\pi i a'\cdot x_0}e^{2\pi i (M^Ta')\cdot\varphi}.
\]
Since $M^T$ is injective, only the mode with index $m'$ can
contribute to the coefficient at $M^Tm'\ne0$. Its ninth entry is
odd. Among the modes of $V$, no two positive exponentials coincide
and none has the index of a negative exponential. It follows from
\eqref{eq:gap-potential} that
\[
 2\pi i (M^Tm'\cdot\lambda)\widehat I_9(M^Tm')
   =-2\pi i s^\mu e^{-|m|_1}e^{2\pi i m'\cdot x_0}.
\]
On the left we used integration by parts, which only requires the
assumed $C^1$ conjugacy. The divisor is
\[
 M^Tm'\cdot\lambda=m'\cdot w_{1:10}(s)=L_m(s).
\]
At $s=s_{j,\pm}$ the left hand side vanishes while the right hand
side is nonzero. At all other points of $U_{j,\pm}$ we obtain
\[
 |\widehat I_9(M^Tm')|
 =\frac{|s|^\mu e^{-|m|_1}}{|L_m(s)|}
 \ \ge\
 \frac{2^{-\mu}|s_{j,\pm}|^\mu e^{-|m|_1}}{2n d_{j,\pm}}
 =32 .
\]
Every Fourier coefficient has modulus at most $\sup|I_9|<1$.
This contradiction completes the exclusion for $s\ne0$.

\emph{On the central slice.}
Return to the original coordinates. At $s=0$, every term of $H-H_0$
and all its first derivatives vanish. Hence
\[
 \dot I=0,\quad \dot\theta=\omega+(v\cdot I)e_{11}.
\]
The orbit of any point of our torus is dense in it, so all its
points have the same action. An embedding of $\T^{12}$ into the
parallel torus at that action has open image by invariance of
domain and closed image by compactness. The two tori therefore
coincide. The conjugacy of the two translations has a lift
$D_0\varphi+y_0(\varphi)$ with $D_0\in\mathrm{GL}(12,\Z)$ and
$y_0$ periodic. Averaging its derivative along $\lambda$ gives
$D_0\lambda=\omega+(v\cdot I)e_{11}$. Such an integer change
preserves the Diophantine property in both directions. Conversely,
each parallel torus with the indicated Diophantine velocity is an
analytic invariant Lagrangian torus. Almost every action on the
slice gives such a velocity by the $I_5$ argument following
\eqref{eq:nu-barrier}, applied with $s=0$. The slice has zero
ambient volume, proving the assertion for every $r\le\epsilon$.
\end{proof}

\emph{The Diophantine parameters of the counterterm equation.}
Apply \cite[Corollaries 4.3 and 4.4]{EFK} after a finite exact
normalization, shrinking the parameter ball until the resulting
embeddings lie in the fixed tube. The initial normalization and
the changes used at good parameters are exact symplectic and
preserve the marking. Thus the torus at a good parameter $c$ has
Liouville class $c$, since its action integrals equal those of
the parallel torus before applying the transformations.

More generally, suppose a frequency map $\Omega(c)$ supplies, for
each label with $\Omega(c)\in\DC(\kappa,\sigma)$, a KAM torus in
the tube with identity angle marking and Liouville class $c$.
By Theorem~\ref{thm:exclusion} it is parallel, say at $I^*$.
Writing $\Gamma_i$ for the image of the $i$th marked cycle gives
\[
 c_i=\int_{\Gamma_i} I\cdot d\theta
     = I^*\cdot\int_{\Gamma_i}d\theta=I_i^* .
\]
Consequently
\[
 \{c:\Omega(c)\in\DC(\kappa,\sigma)\}\subset\{c:c_{11}=0\}.
\]
This implication uses only the tori supplied at good labels, so
it holds for any extension of the frequency map to the other labels.

The exclusion argument admits a variant which also controls
Diophantine tori of smaller dimension.

\begin{remark}
A different choice of the constants $b$ gives zero ambient measure
for the union of all embedded tori in the fixed tube, of any
dimension, whose flows are $C^1$ conjugate to Diophantine
translations. In place of \eqref{eq:b-choice} choose $b$ on each
interval so that $\omega_{12}+b$ is a Liouville irrational.
Density of the Liouville numbers allows all the required upper
bounds on $|b|$. The endpoint intervals and potential are unchanged.

Consider the exceptional set
\[
 \{0\}\ \cup\
 \bigcup_{0\ne a'\in\Z^{10}}\{s:a'\cdot w_{1:10}(s)=0\}.
\]
It is countable, since the polynomials in the union have degree
at most two and are nonzero at the origin by \eqref{eq:alg}.
Suppose an $h$-torus carries a Diophantine translation of frequency
$\lambda\in\R^h$ at a parameter outside this set. Minimality fixes
$s,z$ on the pulled back torus. The lifting argument of
\eqref{eq:angle-winding} gives $M\lambda=w_{1:10}(s)$ with
$M\in\Z^{10\times h}$. If its rank were less than ten, there
would be a nonzero integer row annihilating $M$, contradicting
the choice of $s$. Thus $h\ge10$, $M^T$ is injective, and $X$
sends Haar measure to Haar measure. These are exactly the properties
needed for the ninth action estimate and the averaging of the last
angle. The former excludes $s\in U$. For $s\notin U$ only one
interval contributes, so the latter gives
\[
 M_1\lambda=1,\qquad N_2\lambda=\omega_{12}+b .
\]
For any $A>0$ there are arbitrarily large $Q>0$ with integers $P$
such that
\[
 0<|(QN_2-PM_1)\lambda|=|Q(\omega_{12}+b)-P|<Q^{-A}.
\]
The nonzero integer row on the left has norm at most $C Q$ with
$C$ depending on this torus, since $P/Q$ stays bounded. Taking
$A$ larger than a Diophantine exponent for $\lambda$ gives a
contradiction. All dimensions share the same countable exceptional
set of parameters. Its inverse image under $I\mapsto I_{11}$ has
zero ambient measure. The rational choice of Theorem~\ref{thm:exclusion}
excludes even non-Diophantine irrational translations in dimension
twelve off the central slice, but permits lower dimensional
Diophantine translations as we will see below.

\end{remark}

\subsection{The same potential forces instability}
Keep \eqref{eq:gap-potential} and allow arbitrary intervals and
coefficients in \eqref{eq:F-profile}. We work with the first
transformation \eqref{eq:exact-triangular}, which is valid even
at a zero of a divisor $D_m$. In these coordinates fix
\[
 s=s_{j,+},\qquad z=0,\qquad I_i(0)=0\quad (1\le i\le10).
\]
As long as the trajectory stays in the coordinate domain,
\[
 X(t)=X_0+t\,w_{1:10}(s),\qquad
 I_9(T)=-\int_0^T\partial_{\theta_9}C(X_0+t\,w_{1:10}(s),s,0)\,dt .
\]
The integrand is defined for every $t\in\R$ on this prescribed
angle trajectory. We first compute its mean independently of
how long the Hamiltonian trajectory remains in the domain.

For $m\in\Z^9$ the averaging factor is
\[
 \frac1T\int_0^T e^{2\pi i t D_m(s)}\,dt
  =\begin{cases}
      1,&D_m(s)=0,\\
      \dfrac{e^{2\pi i T D_m(s)}-1}{2\pi i T D_m(s)},&D_m(s)\ne0 .
    \end{cases}
\]
Its modulus is at most one. Since
$\sum_m |m_9 C_m(s,0)|<\infty$, dominated convergence gives
\begin{align*}
 A_j(X_0)
   &=\lim_{T\to\infty}\frac{-1}{T}
      \int_0^T\partial_{\theta_9}C(X_0+t\,w_{1:10}(s),s,0)\,dt\\
   &=-2\pi i\sum_{m\in\Z^9:\ D_m(s)=0}
      m_9 C_m(s,0)e^{2\pi i m\cdot(X_0)_{1:9}} .
\end{align*}
Let $\widetilde m_j\in\Z^9$ consist of the first nine entries
of $m_{j,+}$. Then $D_{\widetilde m_j}(s)=0$. No other mode
contributes to its coefficient as a function of $X_0$, even if
there are further resonances at $s$. Indeed the parity argument
used above gives
\[
 \widehat A_j(\widetilde m_j,0)=-2\pi i s^\mu e^{-|m_{j,+}|_1}\ne0 .
\]
For each $j$ we may therefore choose a phase $X_0$ with
$A_j(X_0)\ne0$. No uniform lower bound in $j$ is required.

In the original variables the chosen initial points are obtained
by applying $\Phi$. Their actions have norm at most
$|s_{j,+}|+C|s_{j,+}|^\mu\to0$. Fix a closed tube about the zero
section contained in the domain of $\Phi^{-1}$, small enough that
its inverse image is compact in the coordinate domain. For every
large $j$ our initial point lies in its interior. If its positive orbit remained
in the tube, compactness would imply existence for all $T>0$ and
$\sup_{T>0}|I_9(T)|<\infty$ in the transformed coordinates. Since
\[
 I_9(T)-I_9(0)=-\int_0^T
 \partial_{\theta_9} C(X_0+t\,w_{1:10}(s),s,0)\,dt ,
\]
we would obtain
\[
 0=\lim_{T\to\infty}I_9(T)/T=A_j(X_0)\ne0.
\]
This proves forward Lyapunov instability. The argument concerns
exit from one fixed tube and uses no extension of $H$ beyond it.

\subsection{Prescribing the relative volume}

\begin{proof}[Proof of Theorem~\ref{thm:spectrum}]
Fix $S,L,M,\varepsilon$ as in the theorem and take an integer
$\mu\ge\max(L+1,M+1,3)$. The potential \eqref{eq:gap-potential}
can be chosen before specifying the intervals that determine $F$.
We prescribe these intervals so that $\mathcal A$ in \eqref{eq:rho-s}
agrees with $S$ up to an error of order $r^{L+1}$ in length on
$[-r,r]$. This calls for a separate approximation on each scale,
since a small fixed error in length need not give any control as
$r$ tends to zero.

Write $A\mathbin{\triangle}B=(A\setminus B)\cup(B\setminus A)$.
For either sign let $J_j$ denote the corresponding component of
$2^{-j-1}<|s|<2^{-j}$, with $j$ sufficiently large. Put
$\eta_j=2^{-j(L+1)}$. Choose a finite union $K_j$ of pairwise
separated closed intervals in $J_j$ such that
\[
 \Leb_1\big((J_j\setminus S)\mathbin{\triangle}K_j\big)<\eta_j .
\]
Indeed, by regularity we may take compact and relatively open
sets $K,O$ with
$K\subset J_j\setminus S\subset O\subset J_j$ and
$\Leb_1(O\setminus K)<\eta_j$. Cover $K$ by the interiors of
finitely many closed intervals contained in $O$ and merge intervals
that meet. An empty union is allowed.

Use the midpoint and half-length of each component of $K_j$ as
$a,R$ and choose positive margins $g$ as in Lemma~\ref{lem:barrier}.
Since this is a finite choice on $J_j$, we can arrange that all
enlarged intervals remain disjoint in $J_j$ and $\sum 4g<\eta_j$
there. On applying Lemmas~\ref{lem:barrier} and~\ref{lem:place}
with the choice \eqref{eq:b-choice}, we obtain
\[
 \begin{array}{ll}
 \omega_{12}+F(s)=-P/Q &\text{on each core},\\
 F(s)=0 &\text{outside all enlarged intervals}.
 \end{array}
\]
On the cores the first and last entries of $\rho(s)$ thus have a
nontrivial integer relation, which excludes membership in $\mathcal A$.

To treat the exterior, write $\rho_0(s)=(w_{1:10}(s),\omega_{12})$.
For $a'\in\Z^{11}\setminus\{0\}$ with $q=|a'|_1$, the polynomial
$a'\cdot\rho_0(s)$ has modulus at least $\gamma q^{-\tau}$ at zero.
The quadratic interpolation bound used for \eqref{eq:good-s} gives
\[
 \Leb_1\{s\in[-1/4,1/4]: |a'\cdot\rho_0(s)|<q^{-\sigma_b}\}
 \le C q^{(\tau-\sigma_b)/2}.
\]
The sum over $a'$ is bounded by
$C\sum_{q\ge1}q^{10+(\tau-\sigma_b)/2}<\infty$. Almost every $s$
belongs to only finitely many of these sublevel sets and is not a
zero of any of the polynomials. At such an $s$ the constant in the
Diophantine inequality can be decreased to accommodate the finite
exceptions. Hence $\rho_0(s)$ is Diophantine almost everywhere.
Applied with $F=0$ identically, the same calculation and the
$I_5$ slicing after \eqref{eq:nu-barrier} show that $m_{H_0}(r)=1$.

On $J_j$ the enlarged intervals with their cores deleted have total
length at most $\sum 4g$. Outside these margins the indicator of
$\mathcal A$ equals that of $J_j\setminus K_j$ almost everywhere.
Therefore
\[
 \Leb_1\big((\mathcal A\mathbin{\triangle} S)\cap J_j\big)
 \le \eta_j+\sum 4g <2\eta_j.
\]
If $2^{-k-1}<r\le2^{-k}$, summation over the two signs gives
\[
 \Leb_1\big((\mathcal A\mathbin{\triangle} S)\cap[-r,r]\big)
 \le 4\sum_{j\ge k}2^{-j(L+1)}\le C_L r^{L+1}.
\]
This includes a possibly incomplete outer shell. In
\eqref{eq:section-avg} the weight is at most $r^{11}$ and its
integral is $c_{12} r^{12}$, where
$c_{12}=\int_{-1}^1(1-t^2)^{11/2}\,dt$. By
Proposition~\ref{prop:exact-profile},
\begin{align*}
 |m_H(r)-D_S(r)|
 &\le C(r^{\mu-1}+r^\delta)+|D_{\mathcal A}(r)-D_S(r)|\\
 &\le C(r^{\mu-1}+r^\delta)
      +\frac{\Leb_1((\mathcal A\mathbin{\triangle}S)\cap[-r,r])}{c_{12}r}
  =O(r^L).
\end{align*}
In the last step $\delta>\mu-1\ge L$. This proves
\eqref{eq:profile-main}. The choice of intervals made no use of
the endpoint intervals $U_{j,\pm}$, but the modes of
\eqref{eq:gap-potential} are still present. Hence the preceding
instability proof applies to every $S$, including the two extreme
choices of the empty set and the whole parameter interval.

We detail the smallness choices for both theorems. The perturbation
in \eqref{eq:real-H} has a factor $s^\mu$, so its action jet of
order $M$ vanishes. Use the fixed complex neighbourhood $\mathcal U$
from the convergence estimates for that equation. First choose
$j_0$ so that $\|V\|_{\mathcal U}<\varepsilon/2$. In
Theorem~\ref{thm:exclusion} this fixes the endpoints, whereas in
the present construction the same $j_0$ works for every $S$.
For each interval the scales $p$ can all be taken larger than
a common $p_*$. At a given $p$ there are $O(p^{3/2})$ terms,
each contributing at most $C p^2 e^{-p/4}$ to the norm of $B$
and at most $Cp^3 e^{-p}$ to that of the sum of the $J_i$. Thus
\[
 \|H-H_0-V\|_{\mathcal U}
 \le C\sum_{p\ge p_*}p^6 e^{-p/4}<\varepsilon/2
\]
for large $p_*$. Each starting scale is then increased as needed
for its own interval and margin while keeping the scales distinct
as in Lemma~\ref{lem:place}. Only after these choices do we take
$Q$ large enough on each interval and determine its residues.
\end{proof}

\begin{proof}[Proof of Corollary~\ref{cor:lim}]
First we show that no other type of limit set is possible. For
any $H$ and $0<r_1<r_2$, every admissible union in $\mathcal B_{r_1}$
remains admissible in $\mathcal B_{r_2}$. Taking suprema of
absolute volumes gives
\[
 m_H(r_2)\ge (r_1/r_2)^d\,m_H(r_1).
\]
Let $t$ be strictly between the lower and upper limits. Choose
$r_n^+\downarrow0$ with $m_H(r_n^+)<t$ and $0<r_n^-<r_n^+$
with $m_H(r_n^-)>t$. Subdivide each $[r_n^-,r_n^+]$ into
finitely many intervals whose endpoint ratios are at most
$1+1/n$. Let $v_n$ be the first subdivision point in increasing
order with $m_H(v_n)\le t$, and $u_n$ its predecessor. Then
\[
 t(1+1/n)^{-d}< (u_n/v_n)^d m_H(u_n)
                  \le m_H(v_n)\le t .
\]
This proves $m_H(v_n)\to t$ without any continuity assumption.
The lower and upper limits themselves are attained along sequences
by boundedness.

Conversely, let $0\le a_-\le a_+\le1$ and choose integer indices
$j_n$ with $j_1\ge3$ and $j_{n+1}-j_n\to\infty$. On each positive
shell $J_j=(2^{-j-1},2^{-j})$ with $j\ge j_1$ put $T(s)=t_j$, taking $t_j=a_-$ for all shells in
each odd block $j_n\le j<j_{n+1}$ and $t_j=a_+$ in each even block.
Partition $J_j$ into $j$ cells of equal length and put in $S$ the
initial fraction $t_j$ of every cell. Reflect $S$ and $T$ across
zero. If $J$ is any complete cell, then
\[
 \int_J(\mathbf{1}_S-T)\,ds=\Leb_1(S\cap J)-t_j\Leb_1(J)=0 .
\]
For $2^{-k-1}<r\le2^{-k}$ with $k\ge j_1$, at most one cell
is incomplete in the integral up to $x\le r$. Consequently
\[
 P(x)=\int_0^x(\mathbf{1}_S(s)-T(s))\,ds,\qquad
 \sup_{0\le x\le r}|P(x)|\le\sup_{j\ge k}\frac{2^{-j-1}}j
 \le \frac rk.
\]
For $W_r(s)=(r^2-s^2)^{11/2}$ on $[0,r]$, integration by parts gives
\[
 \left|\int_0^r W_r(s)(\mathbf{1}_S(s)-T(s))\,ds\right|
 =\left|\int_0^r P(s) W_r'(s)\,ds\right|
 \le \frac{r^{12}}k .
\]
The weighted means of $\mathbf{1}_S$ and $T$ therefore differ
by $O(1/k)$. The weighted mean of $T$ lies in $[a_-,a_+]$. At $r=2^{-j_n}$
it differs from the current block value by at most
\[
 \frac{2r^{11}\,2^{-j_{n+1}}}{c_{12}r^{12}}
       =\frac{2}{c_{12}}2^{j_n-j_{n+1}}\longrightarrow0 .
\]
By Theorem~\ref{thm:spectrum} the two endpoints are the lower and
upper limits for one unstable Hamiltonian with $N_H=H_0$.

To distinguish positive measure from positive limiting density,
take just one interval of length $2^{-2j}$ centred in each positive
shell $J_j$ for all sufficiently large $j$, and no other points
in $S$. The total length up to $r$ is $O(r^2)$ by summation.
If $2^{-k-1}<r\le2^{-k}$, the entire shell $J_{k+2}$ lies in
$[r/8,r/2]$. Its selected interval has length at least $r^2/16$,
and $W_r\ge(3/4)^{11/2}r^{11}$ there. Dividing by $c_{12}r^{12}$
gives $D_S(r)\asymp r$. With $L=2$ the error in
\eqref{eq:profile-main} is of smaller order, hence $m_H(r)\asymp r$.
\end{proof}

\subsection{Resonances beyond a prescribed cutoff}

\begin{proof}[Proof of Corollary~\ref{cor:cutoff}]
Take $\mu\ge L+1$ and set $\kappa=\kappa_b$ and $\sigma=\sigma_b$
in the construction of $E$, increasing $\sigma_b$ if necessary so that
\[
 \sigma>\tau+24+2L(\tau+1).
\]
We first estimate the actions for which the unperturbed frequency
can serve as a comparison at all orders. For $0\ne k\in\Z^{12}$,
$q=|k|_1$ and $|I|<r$ we have
\[
 |k\cdot\nabla H_0(I)|\ge\gamma q^{-\tau}-Crq .
\]
Since $2\kappa<\gamma/2$, a violation of the bound
$2\kappa q^{-\sigma}$ requires $q\ge c r^{-1/(\tau+1)}$.
On each ray $I=t u'$, $0\le t\le r$, $|u'|=1$, the polynomial
\begin{align*}
 k\cdot\nabla H_0(tu')
 &= k\cdot\omega+t\big(u'_{11}(k\cdot v)+ k_{11}(v\cdot u')\big)\\
 &\quad +t^2\big(k_9(u'_{11})^2+2 k_{11}u'_{11}u'_9\big)
\end{align*}
has modulus at least $\gamma q^{-\tau}$ at zero. Interpolation
on $[0,r]$ as in \eqref{eq:good-s} bounds the length of the
sublevel set by $Cr q^{(\tau-\sigma)/2}$ uniformly in the direction.
In polar coordinates the radial weight is at most $r^{11}$ and
there are $O(q^{11})$ vectors of length $q$. It follows that
\begin{align*}
 &\frac{\Leb_{12}\{I\in B_r:\nabla H_0(I)\notin\DC(2\kappa,\sigma)\}}
             {\Leb_{12}(B_r)}\\
 &\qquad\le C\sum_{q\ge c r^{-1/(\tau+1)}}q^{11+(\tau-\sigma)/2}
   \le C' r^{((\sigma-\tau)/2-12)/(\tau+1)}=O(r^L).
\end{align*}

Use the endpoints in Theorem~\ref{thm:exclusion}. Increase $j_0$
before constructing the intervals so that
\[
 |L_m(s)|\le 2n d_{j,\pm}<\kappa |m|_1^{-\sigma}
       \qquad (m=m_{j,\pm},\ s\in U_{j,\pm}).
\]
This is possible by the exponential in $d_{j,\pm}$. Since $m$
is supported in the first nine entries, $U_{j,\pm}$ is disjoint
from $E$. Every sufficiently small $s\in E\setminus\{0\}$ thus
lies in the interior of a unique contributing core.

For each consecutive pair choose $a,R,g$ and the pole scales as
in the proof of Theorem~\ref{thm:exclusion}. The distance of the
enlarged interval from zero is $d_*=|a|-R-g>0$. Impose the further
condition
\[
 |b|\le\kappa\,\Lambda(d_*)^{-\sigma-1}
\]
when choosing $P,Q$ in \eqref{eq:b-choice}. The right hand side
is positive since $\Lambda(d_*)$ is finite. The rounding choice
of $P$ gives $|b|\le 1/(2Q)$, so we can satisfy this condition
together with the bound of Lemma~\ref{lem:barrier}. This completes
the choice of one Hamiltonian for the given function $\Lambda$.

For each small $r$ take all labels
\[
 |I|<r-Cr^\mu,\qquad s\ne0,\qquad
 \nabla H_0(I)\in\DC(2\kappa,\sigma),
\]
where $C$ bounds the displacement of the actions under
$Y=\Phi\circ\Psi$ divided by $r^\mu$. Testing the modes supported
in the first nine positions gives $s\in E$. On the contributing
core $F(s)=b$ and $F'(s)=0$. Hence \eqref{eq:nu-barrier} gives
\[
 \nu(I)=\nabla H_0(I)+b e_{12},\qquad \nu_{12}=-P/Q.
\]
Since $d_*\le|s|\le r$, monotonicity gives
$\Lambda(d_*)\ge\Lambda(r)$. For $1\le q\le\Lambda(r)$ this yields
\[
 |k\cdot\nu(I)|
 \ge 2\kappa q^{-\sigma}-q|b|
 \ge 2\kappa q^{-\sigma}-\kappa q\Lambda(r)^{-\sigma-1}
 \ge \kappa q^{-\sigma}.
\]
By \eqref{eq:normal-good} including its first derivatives, the
image under $Y$ of the parallel torus at this label carries the
translation with velocity $\nu(I)$. Each image is analytic and
Lagrangian and lies in $\mathcal B_r$. The isotopies defining both
flows preserve the identity angle marking used in the divisor
estimates. The product of the Borel set of labels with $\T^{12}$ is
Borel, and the symplectic diffeomorphism $Y$ sends this product
onto a Borel union of the same volume. The discarded slice
$s=0$ is null, and the boundary layer
has relative volume $O(r^{\mu-1})=O(r^L)$. Combining this with
the initial comparison estimate proves the volume assertion.

Reduce $-P/Q=-P'/Q'$ to lowest terms with $Q'>0$. The first
eleven entries of $\nu$, including $\nu_1=1$, agree with those
of $\nabla H_0(I)$ and are Diophantine. If $k\cdot\nu=0$ then
\[
 (Q'k_1-P'k_{12})+\sum_{i=2}^{11}Q'k_i\nu_i=0 .
\]
Independence gives $k_2=\cdots=k_{11}=0$ and $Q'k_1=P'k_{12}$.
Thus the resonance lattice is exactly $\Z(P'e_1+Q'e_{12})$,
and its primitive generator has length greater than $\Lambda(r)$.

Before applying $Y$, every orbit lies on a coset of the kernel of
the character $\theta\mapsto P'\theta_1+Q'\theta_{12}\pmod{\Z}$.
The map
\[
 (t_1,\ldots,t_{11})\longmapsto
 (Q't_1,t_2,\ldots,t_{11},-P't_1)\pmod{\Z^{12}}
\]
is an isomorphism onto that kernel, since the primitive column
$(Q',-P')^T$ extends to a unimodular basis of $\Z^2$. In this
parametrization the velocity is
$\lambda'=(1/Q',\nu_2,\ldots,\nu_{11})$. For any
$0\ne h\in\Z^{11}$ put $h'=(h_1,Q'h_2,\ldots,Q'h_{11})$. Then
\[
 |h\cdot\lambda'|
  =(Q')^{-1}|h'\cdot\nu_{1:11}|
  \ge 2\kappa (Q')^{-\sigma-1}|h|_1^{-\sigma}.
\]
The orbits are dense in these cosets. Their images by $Y$ are the
asserted analytic Diophantine $11$-tori.
\end{proof}

\section{Affine divisors and stability}\label{sec:affine}

We prove Theorem~\ref{thm:affine}. The equations of \eqref{eq:class} are
\begin{equation}\label{eq:affine-flow}
 \dot q=\alpha+As,\qquad \dot x=-f_q,\qquad
 \dot\varphi=\beta+A^T x+f_s,\qquad \dot s=0 .
\end{equation}
Since $s$ is constant, the first two decide stability. For the volume assertion
one must also control the frequencies of the last $m$ angles.
The two issues involve different divisors. Only
$k\cdot(\alpha+As)$ occurs in the equation for the actions.
For a KAM torus we have to estimate, for every $(k,h)\ne0$,
\[
 k\cdot(\alpha+As)+h\cdot(\beta+A^TX+\partial_s f_0(s)),
\]
where $X$ is the mean of $x$ on the proposed torus.
We obtain the required bounds without imposing a lower bound
on the distance between distinct real resonant hyperplanes.

\subsection{Formal division}
On a smaller complex domain, for some $b>0$,
\[
 |f_k(s)|\le C |s|^2 e^{-b|k|_1},\qquad
 |\partial_s f_k(s)|\le C |s|e^{-b|k|_1}.
\]
Consider the formal Fourier solution
\begin{equation}\label{eq:division}
 u(q,s)=-\sum_{k\ne0}\frac{f_k(s)}{2\pi i D_k(s)}e^{2\pi i k\cdot q},
 \qquad (\alpha+As)\cdot u_q=f_0-f .
\end{equation}
For every fixed $j$ the homogeneous term of degree $j$ in $1/D_k$
is $(-k\cdot As)^j/(k\cdot\alpha)^{j+1}$. Its norm on the unit
ball is bounded by $C_j |k|_1^{j+(j+1)\tau}$. Thus each Taylor
coefficient of $u$ is analytic in the angles. At a fixed degree
only finitely many powers of $1/(k\cdot\alpha)$ occur, so the
exponential decay of the Fourier coefficients absorbs their cost.
This argument gives no common complex ball in $s$ on which all
the quotients are holomorphic. For the moment define the formal
transformation
\begin{equation}\label{eq:exact-map}
 (q,\varphi,x,s)=(Q,\phi-u_s(Q,s),X+u_q(Q,s),s).
\end{equation}
The pullback of $x\cdot dq+s\cdot d\varphi$ differs from
$X\cdot dQ+s\cdot d\phi$ by $d(u-s\cdot u_s)$. Substitution gives
\begin{align*}
 N_H(X,s)&=\alpha\cdot X+\beta\cdot s+X^TAs+f_0(s),\\
 \nu(X,s)&=(\alpha+As,\beta+A^TX+\partial_s f_0(s)).
\end{align*}
Varying $X$ gives the entire last block of the frequency span
\eqref{eq:span}. Varying $s$ then supplies $\Ran A$ in the first
block. A nonzero integer annihilator of $A$ exists since $n>m$,
and cannot annihilate $\alpha$. Consequently
\[
 V_H=\R(\alpha,\beta)+(\Ran A\times\R^m),\qquad \ell(H)=2m+1<d .
\]

\subsection{An estimate for the set of actions}
For $K=(k,h)\in\Z^n\times\Z^m$ set $\mathcal L K=(A^Tk,h)$.
For $0<\kappa<\gamma$ we claim that
\begin{equation}\label{eq:slabs}
 \Leb_d\{(X,s)\in B_r^d:\nu(X,s)\notin\DC(\kappa,\tau)\}
       \le C\kappa r^{d-1}.
\end{equation}
Indeed if $\mathcal L K=0$ and $K\ne0$, the divisor is the
constant $k\cdot\alpha$, which satisfies the required bound.
Use the coordinates
\[
 s,\qquad \eta=A^TX+\partial_s f_0(s),\qquad
             \operatorname{proj}_{\ker A^T}X.
\]
Their Jacobian has constant nonzero determinant and their image
on $B_r^d$ lies in a ball of radius $Cr$. The sublevel set for
each remaining $K$ lies in a slab
\[
 |k\cdot\alpha+h\cdot\beta+(\mathcal L K)\cdot(s,\eta)|
      <\kappa |K|_1^{-\tau}
\]
whose volume in that ball is at most
$C r^{d-1}\kappa |K|_1^{-\tau}/|\mathcal L K|$.

To sum, put the integer matrix $\mathcal L$ in Smith normal form.
In the resulting lattice coordinates $(p,v)\in\Z^{2m}\times\Z^{d-2m}$
we have $|\mathcal L K|\asymp |p|$ and $|K|_1\asymp |p|+|v|$.
On $R\le |K|_1<2R$,
\[
 \sum_{\mathcal L K\ne0}\frac{|K|_1^{-\tau}}{|\mathcal L K|}
 \le C R^{d-2m-\tau}\sum_{0<|p|\le CR}|p|^{-1}
 \le C'R^{d-1-\tau}
\]
where the sum on the left is over this shell. Here $2m\ge2$.
The gain of one power in $R$ comes from
\[
 \sum_{0<|p|\le CR}|p|^{-1}
 \le C'\sum_{j=1}^{\lceil CR\rceil}j^{2m-2}
 \le C''R^{2m-1}.
\]
Keeping this factor allows the original exponent $\tau>d-1$.
Summing over dyadic $R$ proves \eqref{eq:slabs}.

\subsection{Analytic embeddings on the retained set}
Fix a label $(X,s)\in B_r^d$ with $\nu(X,s)\in\DC(r^2,\tau)$.
At this $s$ let $u$ be the series in \eqref{eq:division} and
let $v$ be the series obtained by differentiating its individual
coefficients once in $s$. Explicitly, if $v_k$ denotes the
coefficient of mode $k\ne0$, then
\[
 2\pi i v_k=-\frac{\partial_s f_k}{D_k}
                     +\frac{f_k A^Tk}{D_k^2}.
\]
This defines $v$ directly at the retained parameter. It avoids
any differentiation of a map whose domain is only the set of
Diophantine labels. Put $K_r=c r^{-1/(\tau+1)}$.
With $c$ small enough,
\[
 |D_k(s)|\ge
 \begin{cases}
 (\gamma/2)|k|_1^{-\tau},& 0<|k|_1\le K_r,\\
 r^2|k|_1^{-\tau},& |k|_1>K_r.
 \end{cases}
\]
The first inequality follows from $|k\cdot As|\le C r |k|_1$,
and the second uses the mode $(k,0)$. The differentiated inverse
costs at most $C |k|_1/|D_k|^2$. On a fixed smaller angle strip
the low modes therefore have absolutely summable majorants after
division of $u_Q$ by $|s|^2$ and of $v$ by $|s|$. For the high
modes the corresponding bounds are at most
\[
 C r^{-4}\sum_{j>K_r} j^{n+2\tau+2}e^{-bj/2}=o(1).
\]
In particular, including $s=0$ by direct evaluation,
\[
 \|u_Q\|\le C|s|^2,\qquad \|v\|\le C|s|.
\]
The same estimates with any fixed extra power of $|k|_1$
control angular derivatives on a narrower strip. These series
converge uniformly and depend continuously on the retained labels
at fixed $r$. Multiplying the displayed formula for $v_k$ by
$D_k$ and using $2\pi iD_k u_k=-f_k$ gives
\[
 2\pi iD_k v_k+2\pi i A^Tk\,u_k=-\partial_s f_k .
\]
Together with \eqref{eq:division} this yields
\begin{align*}
 D_Q u_Q\,(\alpha+As)&=-f_q,\\
 D_Qv\,(\alpha+As)+A^Tu_Q&=\partial_s f_0-f_s .
\end{align*}
It follows from \eqref{eq:affine-flow} that
\[
 (Q,\phi)\longmapsto(Q,\phi-v(Q,s),X+u_Q(Q,s),s)
\]
conjugates the translation of frequency $\nu(X,s)$ to the flow
on its image. This is an analytic embedding, and the restriction
of the canonical one-form pulls back to
$X\cdot dQ+s\cdot d\phi+d_Q(u-s\cdot v)$, so the image is Lagrangian.

Use all retained labels in the closed ball of radius $r-2Cr^2$,
where $C>0$ bounds the displacement divided by $r^2$.
The image is compact and contains whole tori in $\mathcal B_r$.
On each fixed $(Q,s)$ fibre the map in $(\phi,X)$ is a translation.
Thus Fubini's theorem identifies the volume of the union exactly
with the volume of the labels. The discarded boundary layer has
volume $O(r^{d+1})$, and \eqref{eq:slabs} with $\kappa=r^2$
gives the same bound for the discarded labels. This proves the
relative estimate $1-C'r$.

\subsection{Analytic division and resonant drift}
Suppose \eqref{eq:cancellation} holds. Shrink $\delta$ so that the
coefficient estimates hold on the complex ball of radius $\delta$.
Write $a=A^Tk$, $b_k=k\cdot\alpha$. When $a=0$ the central
Diophantine bound suffices for division. If $a\ne0$, then
$|a|\ge1$. When $|b_k|/|a|\ge\delta/2$, on $|s|<\delta/8$ we have
$|D_k(s)|\ge3\delta |a|/8$. In the remaining case put
\[
 e=a/|a|,\qquad p=s-(e\cdot s)e-(b_k/|a|)e .
\]
Then $D_k(p)=0$ and $|p|\le5\delta/8$. The restriction of $f_k$
to this complex hyperplane vanishes in the ball of radius $\delta$
since it vanishes on its real section, which contains a relative
open ball. For $m=1$ this section is the point itself. Thus
\[
 \frac{f_k(s)}{D_k(s)}
 =\frac{1}{|a|}\int_0^1 e\cdot\partial_s f_k(p+t(s-p))\,dt
\]
extends holomorphically and is bounded by $C e^{-b|k|_1}$. In all
cases the quotient is bounded by $C |k|_1^\tau e^{-b|k|_1}$.
The series \eqref{eq:division} is analytic near the zero section,
where it vanishes to second order in $s$. Hence \eqref{eq:exact-map}
realizes the exact conjugacy and
\[
 |x(t)-x(0)|\le 2\sup_Q|u_Q(Q,s(0))|\le C|s(0)|^2 .
\]
Any local conjugacy as in (iii) implies stability by compactness
of the zero section and constancy of the new actions.

If \eqref{eq:cancellation} fails, there are $s_j\to0$ and
$k_j\ne0$ with $D_{k_j}(s_j)=0$ and $f_{k_j}(s_j)\ne0$. The
Hamiltonian is affine in $x$ and extends to every real $x$ for
these parameters. The equations integrate successively in $q,x,\varphi$.
At $s=s_j$ put $q(0)=q_0$. The first two equations of \eqref{eq:affine-flow} give
\[
 \frac{x(T)-x(0)}{T}=-2\pi i\sum_{k\ne0}
 k f_k(s_j)e^{2\pi i k\cdot q_0}
       \int_0^1 e^{2\pi i T tD_k(s_j)}\,dt .
\]
The integral has modulus at most one. For each fixed mode it
tends to the indicator of $D_k(s_j)=0$, which gives
\[
 \lim_{T\to\infty}\frac{x(T)-x(0)}{T}
   =-2\pi i\sum_{D_k(s_j)=0} k f_k(s_j)e^{2\pi i k\cdot q(0)} .
\]
Absolute convergence justifies termwise averaging. If $R_j(q_0)$
denotes this limit, Parseval's identity yields
\[
 \int_{\T^n}|R_j(q_0)|^2\,dq_0
 =4\pi^2\sum_{D_k(s_j)=0}|k|^2|f_k(s_j)|^2
 \ge 4\pi^2|k_j|^2|f_{k_j}(s_j)|^2>0 .
\]
Choose $q_0$ with $R_j(q_0)\ne0$. Then
$x(T)=x(0)+T R_j(q_0)+o(T)$ as $T\to+\infty$.
Taking $x(0)=0$ proves instability and completes the proof of
Theorem~\ref{thm:affine}.

\subsection{An entire example and genericity}
There are always nonzero real resonant parameters tending to zero.
Indeed, choose $U\in\mathrm{GL}(n,\Z)$ with $UAe_1=g e_1$ for
some positive integer $g$. Put $\alpha'=U\alpha$. Choose integers
$p_j\ne0,q_j$ with $q_j/p_j\to-\alpha'_1/\alpha'_2$. Then
\[
 k_j=U^T(p_j,q_j,0,\ldots,0)^T,\qquad
 s_j=-\frac{p_j\alpha'_1+q_j\alpha'_2}{g p_j}\,e_1
\]
satisfy $D_{k_j}(s_j)=0$ and $0\ne s_j\to0$. In particular
\[
 f_*(q,s)=\left(\sum_{a=1}^m s_a^2\right)
            \sum_{k\ne0}e^{-|k|^2}e^{2\pi i k\cdot q}
\]
is entire and violates \eqref{eq:cancellation} at every such pair.
Its mean is zero, so the stable system $f=0$ and the unstable
system $f=f_*$ have the same quadratic normal form. For $f_*$ the only linear integrals in the actions are combinations
of the entries of $s$. Indeed, conservation of $c\cdot x+b'\cdot s$
would give $(c\cdot k)(f_*)_k(s)=0$ for all $k$, hence $c=0$.

More generally fix $\rho,R>0$ and give the potentials the supremum
norm on the product $|\operatorname{Im}q|_\infty\le\rho$, $|s|\le R$.
Take functions continuous there, holomorphic inside, real on the
real locus and vanishing to order two at $s=0$. These form a real
Banach space. By Theorem~\ref{thm:affine} the unstable potentials
are exactly
\[
 \bigcap_{N\ge1}
 \bigcup_{\substack{k\ne0,\ s\in\R^m,\ 0<|s|<R/(N+1)\\D_k(s)=0}}
              \{f:f_k(s)\ne0\}.
\]
Each union is open and dense since it contains the complement of
the kernel of a continuous evaluation which is nonzero on $f_*$.
By Baire's theorem the unstable set is a dense $G_\delta$.
The stable potentials are also dense. The product Fej\'er means
in the real angles converge in this norm by uniform continuity
on the closed domain. Each finite Fourier sum satisfies
\eqref{eq:cancellation} near zero since $D_k(0)\ne0$ for its
finitely many nonconstant modes.

\section*{Statements and Declarations}

\runinhead{Author Contributions.}
This work is single-authored. The author is responsible for the
conception of the study, the mathematical results and proofs, and
the preparation of the manuscript.

\runinhead{Data Availability.}
Data sharing is not applicable to this article, since no datasets were
generated or analysed during the current study.

\runinhead{Conflict of interest.}
The author declares that there is no conflict of interest.

\runinhead{AI usage statement.}
The author used AI-assisted tools to improve the readability of the
manuscript, including language editing, the refinement of mathematical
exposition, and the simplification of some proofs. The author takes full
responsibility for the mathematical content, arguments, and conclusions
of the paper.

\end{document}